\documentclass[final,10pt]{elsarticle}
\usepackage{lineno} 
\usepackage{version} 
\usepackage{url} 
\usepackage{color} 
\usepackage{amsmath, amsthm, amssymb, amsfonts} 
\usepackage{mathtools} 
\usepackage{bm} 
\usepackage{cases} 
\usepackage{stmaryrd} 
\usepackage{accents} 
\usepackage{mathrsfs} 
\usepackage{graphicx} 
\usepackage{epstopdf} 
\usepackage{caption} 
\usepackage{subcaption}  
\usepackage{booktabs} 
\usepackage{multirow} 
\usepackage{makecell}
\usepackage{algorithm}
\usepackage{algorithmicx}
\usepackage{algpseudocode}
\usepackage{fancybox} 
\usepackage{tikz}
\usetikzlibrary{arrows.meta,calc}
\usepackage{appendix} 
\usepackage[notcite,notref]{showkeys} 
\usepackage{hyperref} 
\modulolinenumbers[5]

\journal{}

\catcode`\@=11 \theoremstyle{plain}
\@addtoreset{equation}{section}

\@addtoreset{figure}{section}
\renewcommand\thefigure{\thesection.\@arabic\c@figure}
\@addtoreset{table}{section}
\renewcommand\thetable{\thesection.\@arabic\c@table}

\floatname{algorithm}{Algorithm}
\newtheorem{thm}{\bf Theorem}

\newenvironment{theorem}{\begin{thm}} {\end{thm}}
\newtheorem{cor}{\bf Corollary}

\newenvironment{corollary}{\begin{cor}} {\end{cor}}
\newtheorem{lmm}{\bf Lemma}

\newenvironment{lemma}{\begin{lmm}}{\end{lmm}}
\theoremstyle{remark}
\newtheorem{rem}{\textbf{Remark}}

\def \ri {{\rm i}}
\newcommand{\bs}[1]{\boldsymbol{#1}}

\graphicspath{{./figs/}} {}

\begin{document}
	
		\begin{frontmatter}
		\title{Fast high-order boundary integral method for three-dimensional multiple scattering by axisymmetric scatterers}
		
		\author[fn1]{Jingxiong Chen}
		\author[fn1]{Linfeng Xia}
		\author[fn1]{Heng Yuan}
		\author[fn1]{Bo Wang\corref{cor1}}
		\ead{bowang@hunnu.edu.cn}
		
		\cortext[cor1]{Corresponding author}
		
		\address[fn1]{LCSM, Hunan Normal University, Changsha, Hunan 410081, P. R. China.}
		
	\begin{abstract}
			In this paper, we present a high-order fast multipole boundary integral method for three-dimensional acoustic scattering by multiple axisymmetric obstacles with arbitrarily oriented axes of revolution. The main challenge is to accurately evaluate singular and nearly singular interactions while retaining efficient fast multipole method (FMM) acceleration for large-scale configurations. We develop a unified quadrature framework combining kernel decomposition, azimuthal modal integration, and composite Gauss--GLOFs quadrature. A dimensionless proximity indicator is introduced to identify inter-body interactions requiring specialized quadrature. The meridional interval is split at the target parameter for self-interactions and at the closest-point parameter for nearly singular inter-body interactions, allowing the same quadrature procedure to handle logarithmic singularities arising after azimuthal integration. These high-order quadrature contributions are incorporated as local corrections to a standard tensor-product discretization, allowing the global matrix--vector products to be accelerated by the FMM. Numerical examples demonstrate the accuracy and efficiency of the method for large-scale three-dimensional acoustic scattering problems involving close axisymmetric obstacles.
	\end{abstract}
		
		
	\end{frontmatter}
	
\section{Introduction}\label{sec1} 
Multiple scattering of time-harmonic waves arises in underwater acoustics, electromagnetic wave propagation, and the design of acoustic metamaterials, where interactions among many obstacles govern the overall wave response~\cite{martin2006multiple,ishimaru2017electromagnetic,li2024willis}. Waves scattered by one obstacle illuminate the others and undergo repeated scattering, producing collective effects that depend on the shapes, orientations, and relative positions of the obstacles~\cite{martin2006multiple}. Predicting these effects is particularly challenging for large three-dimensional configurations: long-range interactions couple all scatterers, while small separation distances introduce rapidly varying fields that require fine spatial resolution. The coexistence of these global interactions and local geometric scales makes it difficult to maintain high accuracy at an affordable computational cost.

Volume discretization methods, including finite difference~\cite{kostin2019direct}, finite element~\cite{jiang2013numerical,bao2021adaptive}, and finite volume methods~\cite{long2015development}, provide flexible tools for wave propagation and scattering. For exterior problems, however, they generally require truncating the unbounded domain and imposing artificial boundary conditions or introducing perfectly matched layers (PMLs). This truncation becomes more demanding for multiple scatterers. A single artificial boundary enclosing a widely distributed configuration may require meshing a large region of otherwise homogeneous space, whereas separate truncation boundaries must account for both outgoing waves and waves incident from other scatterers. Jiang et al.~\cite{jiang2012adaptive} developed an adaptive uniaxial PML finite element method for three-dimensional multiple scattering, using separate bounded domains around individual scatterers and coupling their fields through wave propagation operators. Xie et al.~\cite{xie2020efficient} proposed an iterative method for multiple scattering in locally inhomogeneous media, combining outgoing-wave decomposition on artificial boundaries with spectral element discretization, nonreflecting boundary conditions, and GMRES iteration. These approaches reduce the cost of global truncation, but accurate treatment of artificial boundaries and inter-body coupling remains essential; closely spaced scatterers further constrain the placement of separate truncation boundaries. 

For homogeneous exterior media, boundary integral formulations reduce the problem to the scatterer surfaces and satisfy the radiation condition at infinity~\cite{colton2013integral,colton2013inverse}. Fourier--Nystr\"om discretization and efficient modal Green's function evaluation~\cite{young2012high,garritano2022efficient} have enabled high-order solvers for multiple axisymmetric bodies, periodic arrays, and quasi-axisymmetric structures~\cite{hao2015efficient,liu2016efficient,lai2026spectral}; related spectral schemes have also been developed for three-dimensional elastic scattering~\cite{dong2022spectral,lai2022axisymmetric}. Maintaining this accuracy for closely spaced bodies requires specialized treatment of singular self-interactions and nearly singular inter-body integrals. Kernel splitting~\cite{helsing2014explicit} and singularity swapping~\cite{bao2024swapping} provide effective quadrature strategies, while azimuthal integration reduces three-dimensional surface integrals to meridional integrals with logarithmic singularities or sharp peaks~\cite{helsing2014explicit,hua2026fft}. For large configurations, the dense global coupling further requires fast summation. The fast multipole method (FMM)~\cite{rokhlin1985rapid,greengard1987fast}, combined with high-order integral discretization and scattering matrices, supports efficient multi-particle solvers in homogeneous, layered, and periodic media~\cite{lai2014layered,lai2015periodic,lai2019framework,lai2022inverse,zhang2026layered,ganesh2024fast}. However, target-dependent quadrature nodes or weights do not directly fit the point-source summation structure of a standard FMM. In our recent work on two-dimensional multiple scattering~\cite{chen2026high}, a smooth cutoff reconciles the two by separating local nearly singular contributions, treated by singularity swapping, from smooth global interactions evaluated by the trapezoidal rule and accelerated by the FMM. Extending this approach to three dimensions calls for accurate singular and nearly singular surface quadrature that remains compatible with fast multipole acceleration.

In this paper, we develop a fast high-order boundary integral method for three-dimensional acoustic scattering by multiple axisymmetric obstacles with arbitrarily oriented axes of revolution. The central ingredient is a unified treatment of singular self-interactions and nearly singular inter-body interactions through kernel decomposition, azimuthal modal integration, and composite Gauss--GLOFs quadrature based on the generalized log orthogonal functions of Chen et al.~\cite{chen2022log}. The exponential mapping underlying this quadrature concentrates nodes near an endpoint and makes it particularly effective for the logarithmic behavior arising after azimuthal integration. Splitting the meridional interval at the target parameter for self-interactions, or at the closest-point parameter for nearly singular interactions, places the difficult region at the endpoints of the resulting subintervals. This construction resolves both logarithmic singularities and sharply peaked near-singular kernels within the same quadrature framework, with a tunable node distribution. For self-interactions, our error analysis establishes superalgebraic convergence of the meridional quadrature under the stated smoothness assumptions. To combine this accuracy with fast summation, we express the specialized quadrature contributions as local corrections to a standard tensor-product discretization, whose global kernel sums are accelerated by the FMM. Numerical experiments demonstrate high-order convergence, high accuracy at very small separation distances, and efficient matrix--vector products for large configurations.

The rest of the paper is organized as follows. We first present the mathematical model and boundary integral formulation in Section~\ref{sec2}, followed by the high-order Nystr\"om discretization in Section~\ref{sec3}. To evaluate the resulting matrix entries accurately, Section~\ref{sec4} develops quadrature rules for nonsingular, singular, and nearly singular interactions and analyzes the quadrature error for self-interactions. These rules are then incorporated into the FMM-accelerated iterative solver in Section~\ref{sec5} through local quadrature corrections. Numerical experiments in Section~\ref{sec6} show the accuracy and efficiency of the complete method, with particular attention to closely spaced scatterers. Section~\ref{sec7} closes with concluding remarks and directions for future work.

\section{Model problem and boundary integral formulation}\label{sec2}

In this section, we introduce the three-dimensional acoustic scattering problem by multiple axisymmetric scatterers and present the corresponding boundary integral formulation.

\subsection{Geometry of multiple axisymmetric scatterers}
\begin{figure}[htbp]
	\centering
	\includegraphics[width=0.6\textwidth]{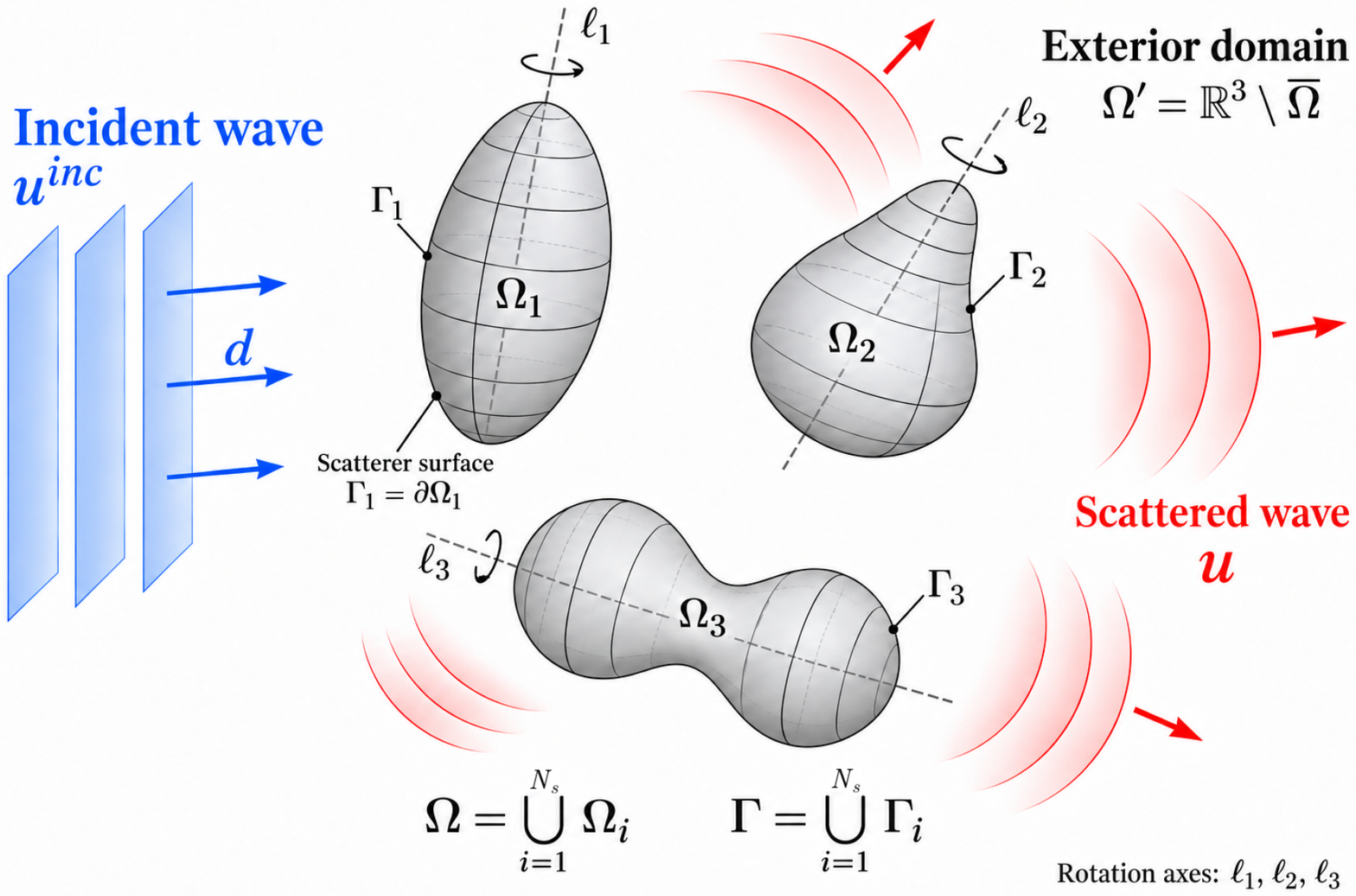}
	\caption{A scattering configuration for multiple axisymmetric scatterers.}
	\label{fig:scattering-configuration}
\end{figure}

Let $\Omega_i\subset\mathbb{R}^3$, $i=1,\ldots,N_s$ be a collection of $N_s$ disjoint, bounded, and impenetrable axisymmetric scatterers, with smooth boundaries $\Gamma_i=\partial\Omega_i$. Denote by $\Omega=\bigcup_{i=1}^{N_s}\Omega_i$ the domain occupied by all the scatterers, with boundary $\Gamma=\bigcup_{i=1}^{N_s}\Gamma_i$. The unbounded exterior domain is denoted by $\Omega_e=\mathbb{R}^3\setminus\overline{\Omega}$. Figure~\ref{fig:scattering-configuration} illustrates the scattering configuration.

\begin{figure}[htbp]
	\centering
	\includegraphics[width=0.6\textwidth]{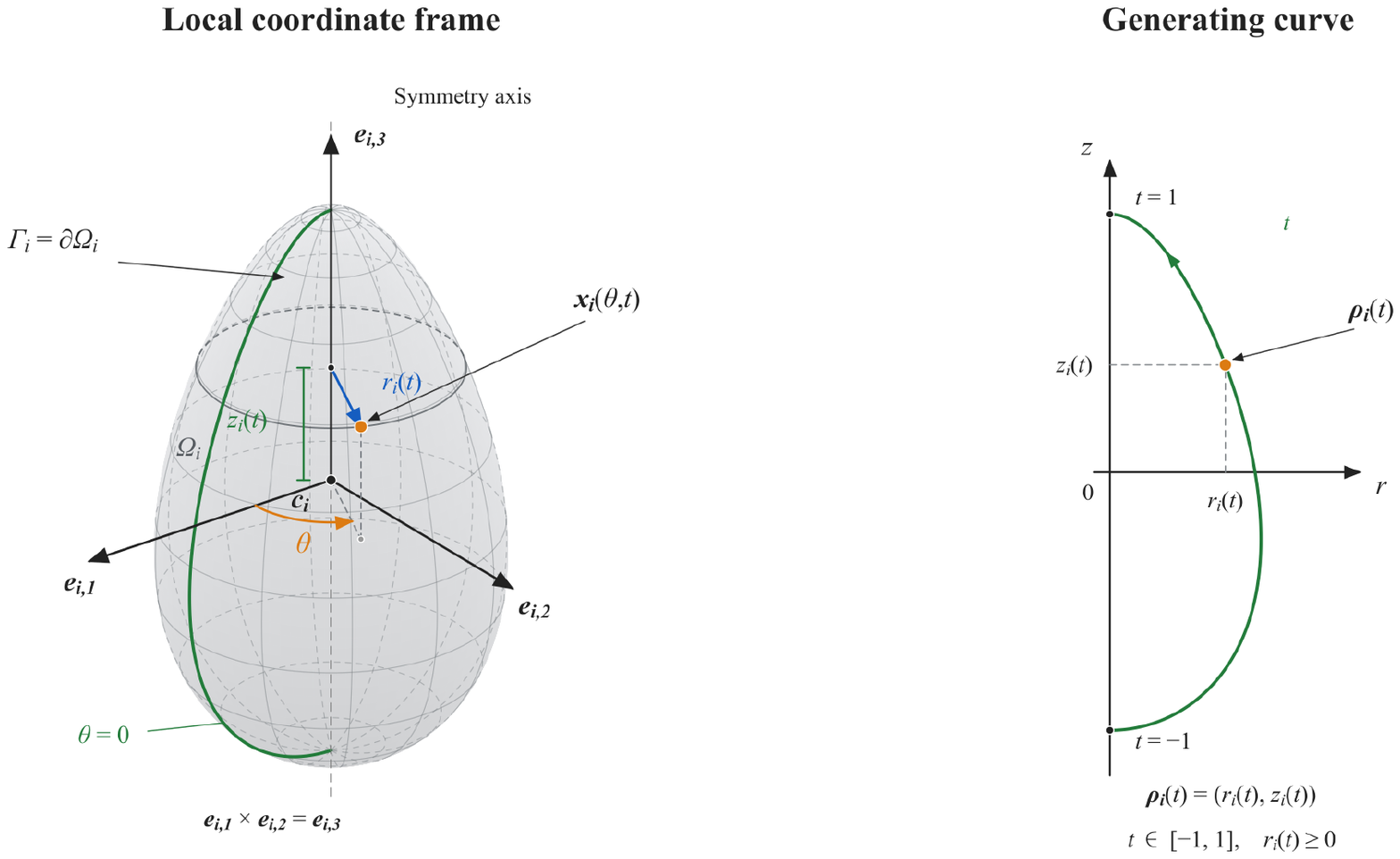}
	\caption{Local coordinate frame and generating curve of an axisymmetric scatterer.}
	\label{fig:geometry}
\end{figure}

For each scatterer $\Omega_i$, let $\boldsymbol{c}_i\in\mathbb{R}^3$ be a reference point on its symmetry axis $\ell_i$.  We introduce a local orthonormal coordinate system $\{\mathbf{e}_{i,1},\mathbf{e}_{i,2},\mathbf{e}_{i,3}\}$  with origin at $\boldsymbol{c}_i$, see Fig.  \ref{fig:geometry}, where $\mathbf{e}_{i,3}$ is aligned with the symmetry axis $\ell_i$. Under this coordinates, the axisymmetric scatterer can be described by the generating curve $\gamma_i$ (see Fig.  \ref{fig:geometry}) with parametrization given by
\begin{equation}
\boldsymbol{\rho }_i(t)=\bigl( r_i(t),z_i(t) \bigr) ,\qquad t\in [-1,1],
\end{equation}
where $r_i(t)\ge 0$.  Then, the boundary $\Gamma_i$ is parametrized as
\begin{equation}
	\boldsymbol{x}_i(\theta,t) = \boldsymbol{c}_i + r_i(t)\cos\theta\,\mathbf{e}_{i,1} + r_i(t)\sin\theta\,\mathbf{e}_{i,2} + z_i(t)\mathbf{e}_{i,3},\quad (\theta,  t)\in[0,2\pi)\times[-1,1].
	\label{eq:surface-parametrization}
\end{equation}
In this paper, we consider the general configuration that the symmetry axes of the scatterers may have arbitrary positions and orientations. 

\subsection{Scattering problem and boundary integral formulation}
Consider the scattering of time-harmonic acoustic waves by axisymmetric scatterers introduced above. The scattered field $u(\boldsymbol{x})$ satisfies the exterior Helmholtz problem:
\begin{equation}
	\begin{cases}
		\Delta u(\boldsymbol{x})+\kappa^2u(\boldsymbol{x})=0,
		& \boldsymbol{x}\in\Omega_e, \\[4pt]
		u(\boldsymbol{x})=g(\boldsymbol{x}),
		& \boldsymbol{x}\in\Gamma, \\[4pt]
		\displaystyle
		\lim_{r\to\infty}
		r\left(
		\frac{\partial u}{\partial r}
		-\mathrm{i}\kappa u
		\right)=0,
		& r=|\boldsymbol{x}|.
	\end{cases}
	\label{eq:multi-BVP}
\end{equation}
Here, $\kappa>0$ denotes the wavenumber, $g(\boldsymbol{x})$ is the prescribed Dirichlet boundary data, and the Sommerfeld radiation condition is imposed at infinity.

The scattered field $u(\boldsymbol{x})$ can be represented as a superposition of combined-field layer potentials over the individual scatterer boundaries:
\begin{equation}
u(\boldsymbol{x})=\sum_{i=1}^{N_s}{\int_{\Gamma _i}{\left( \frac{\partial G_{\kappa}(\boldsymbol{x},\boldsymbol{y})}{\partial \boldsymbol{n}_{\boldsymbol{y}}}-\mathrm{i}\eta G_{\kappa}(\boldsymbol{x},\boldsymbol{y}) \right) \phi ^i(\boldsymbol{y})\,\mathrm{d}S_{\boldsymbol{y}},\qquad \boldsymbol{x}}}\in \Omega _e,
	\label{eq:multi-representation}
\end{equation}
where $\phi$ is the unknown density defined on $\Gamma$, with $\phi^i=\phi|_{\Gamma_i}$ denoting its restriction to $\Gamma_i$, and $\eta$ is a real coupling parameter satisfying $\eta > 0$ (cf.~\cite{kress1983condition}), $\boldsymbol{n}_{\boldsymbol y}$ denotes the outward unit normal at $\boldsymbol{y}\in\Gamma$, directed into the exterior domain $\Omega_e$, and
\begin{equation}
	G_\kappa(\boldsymbol{x},\boldsymbol{y}) = \frac{\mathrm{e}^{\mathrm{i}\kappa|\boldsymbol{x}-\boldsymbol{y}|}}{4\pi|\boldsymbol{x}-\boldsymbol{y}|},
	\label{eq:3d-green}
\end{equation}
is the fundamental solution of the three-dimensional Helmholtz equation. By taking the boundary trace on $\Gamma_i$ and enforcing the Dirichlet boundary condition in \eqref{eq:multi-BVP}, we obtain
\begin{equation}\label{eq:multi-BIE}
\frac{1}{2}\phi ^i(\boldsymbol{x})+\sum_{j=1}^{N_s}{\int_{\Gamma _j}{\left( \frac{\partial G_{\kappa}(\boldsymbol{x},\boldsymbol{y})}{\partial \boldsymbol{n}_{\boldsymbol{y}}}-\mathrm{i}\eta G_{\kappa}(\boldsymbol{x},\boldsymbol{y}) \right) \phi ^j(\boldsymbol{y})\,\mathrm{d}S_{\boldsymbol{y}}}}=g(\boldsymbol{x}),\quad \forall\boldsymbol{x}\in \Gamma _i,
\end{equation}
for all $i=1, 2, \cdots, N_s$.

The normal derivative of $G_{\kappa}$ with respect to the source variable
$\boldsymbol{y}$ is given by
\begin{equation}
	\begin{aligned}
		\frac{\partial G_{\kappa}(\boldsymbol{x},\boldsymbol{y})}{\partial \boldsymbol{n}_{\boldsymbol{y}}}
		&= \nabla_{\boldsymbol{y}}G_{\kappa}(\boldsymbol{x},\boldsymbol{y})\cdot \boldsymbol{n}_{\boldsymbol{y}}= \frac{\mathrm{e}^{\mathrm{i}\kappa |\boldsymbol{x}-\boldsymbol{y}|}}{4\pi |\boldsymbol{x}-\boldsymbol{y}|^3}\left( 1-\mathrm{i}\kappa |\boldsymbol{x}-\boldsymbol{y}| \right) (\boldsymbol{x}-\boldsymbol{y})\cdot \boldsymbol{n}_{\boldsymbol{y}},
	\end{aligned}
	\label{eq:3d-green-normal-derivative}
\end{equation}
where $\boldsymbol{x}$ and $\boldsymbol{y}$ denote the target and source points, respectively.

\section{High order Nystr\"om discretization}
\label{sec3}

In this section, we establish a high order Nystr\"om discretization for the boundary integral equations~\eqref{eq:multi-BIE} by first recasting the equations in terms of surface parameters, constructing cardinal bases in the meridional and azimuthal directions, and finally assembling the global block linear system via collocation at the resulting surface nodes.

\subsection{Parametric form of the boundary integral equations}
\label{subsec:parametric-bie}

For a target point $\boldsymbol{x}_i(\theta,t)\in\Gamma_i$ and a source point $\boldsymbol{x}_j(\theta^{\prime},t^{\prime})\in\Gamma_j$, the surface parametrization~\eqref{eq:surface-parametrization} yields a surface Jacobian factor
\begin{equation}
	J_j(\theta^{\prime},t^{\prime}) \coloneqq \left| \frac{\partial \boldsymbol{x}_j}{\partial \theta^{\prime}}(\theta^{\prime},t^{\prime}) \times \frac{\partial \boldsymbol{x}_j}{\partial t^{\prime}}(\theta^{\prime},t^{\prime}) \right| = r_j(t^{\prime}) \left|\boldsymbol{\rho}_j^{\prime}(t^{\prime})\right|,
	\label{eq:surface-jacobian}
\end{equation}
where $\boldsymbol{\rho}_j^{\prime}(t') = \bigl(r_j^{\prime}(t'),z_j^{\prime}(t')\bigr)$ is the derivative of $\boldsymbol{\rho}_j(s)$ at point $s=t'$. The axial symmetry of the scatterer implies that  $J_j(\theta^{\prime},t^{\prime})$ is independent of the azimuthal variable $\theta^{\prime}$, we denote it simply by $J_j(t^{\prime})$ in what follows. The differential surface element on $\Gamma_j$ is therefore $\mathrm{d}S_{\boldsymbol y} = J_j(t^{\prime})\,\mathrm{d}\theta^{\prime}\mathrm{d}t^{\prime}$.

Denote by 
\begin{align}
	S_{ij}(\theta,t;\theta^{\prime},t^{\prime}) &= G_\kappa\!\left( \boldsymbol{x}_i(\theta,t), \boldsymbol{x}_j(\theta^{\prime},t^{\prime}) \right), \quad
	D_{ij}(\theta,t;\theta^{\prime},t^{\prime}) &= \frac{\partial G_\kappa\!\left( \boldsymbol{x}_i(\theta,t), \boldsymbol{x}_j(\theta^{\prime},t^{\prime}) \right)}{\partial \boldsymbol{n}_j(\theta^{\prime},t^{\prime})}, \label{eq:param-double-kernel}
\end{align}
where the outward unit normal at the source point $\bs x_j(\theta',  t')$ is given by
\begin{equation}
	\boldsymbol{n}_j(\theta^{\prime},t^{\prime})=\frac{1}{\left|\boldsymbol{\rho}_j^{\prime}(t^{\prime})\right|}\left[z_j^{\prime}(t^{\prime})\cos\theta^{\prime}\,\mathbf{e}_{j,1}+z_j^{\prime}(t^{\prime})\sin\theta^{\prime}\,\mathbf{e}_{j,2}-r_j^{\prime}(t^{\prime})\,\mathbf{e}_{j,3}\right].
	\label{eq:source-normal}
\end{equation}
Apparently, we have
\begin{equation*}
\begin{split}
\int_{\Gamma _j}G_{\kappa}(\boldsymbol{x},\boldsymbol{y})\phi^j(\boldsymbol{y})\,\mathrm{d}S_{\boldsymbol{y}}=&\int_{-1}^{1}\int_{0}^{2\pi} S_{ij}(\theta,t;\theta',t')\phi^j(\theta',t')J_j(t')\,\mathrm{d}\theta'\mathrm{d}t':=\mathcal{S}_{ij}[\phi^j](\theta,t),\\
\int_{\Gamma _j}\frac{\partial G_{\kappa}(\boldsymbol{x},\boldsymbol{y})}{\partial \boldsymbol{n}_{\boldsymbol{y}}} \phi^j(\boldsymbol{y})\,\mathrm{d}S_{\boldsymbol{y}}=&\int_{-1}^{1}\int_{0}^{2\pi} D_{ij}(\theta,t;\theta',t')\phi^j(\theta',t')J_j(t')\,\mathrm{d}\theta'\mathrm{d}t':=\mathcal{D}_{ij}[\phi^j](\theta,t). 
\end{split}
\end{equation*}
Substituting the parameterized kernels \eqref{eq:param-double-kernel} and the surface element into \eqref{eq:multi-BIE}, the boundary integral equation on $\Gamma_i$ takes the parametric form
\begin{equation}\label{eq:parametric-bie}
\frac{1}{2}\phi ^i(\theta ,t)+\sum_{j=1}^{N_s}\big[\mathcal{D}_{ij}[\phi^j](\theta,t)-\ri\eta \mathcal{S}_{ij}[\phi^j](\theta,t)\big]=g\bigl( \boldsymbol{x}_i(\theta ,t) \bigr)\quad (\theta,  t)\in[0,2\pi)\times[-1,1],
\end{equation}
for all $i=1, 2, \cdots, N_s$.

\subsection{High order Nystr\"om discretization}
\label{subsec:High-discretization}

To discretize the parametric integral equation~\eqref{eq:parametric-bie}, we construct cardinal basis functions in the meridional and azimuthal directions and approximate the density $\{\phi_i(\theta,t)\}_{i=1}^{N_s}$ using their tensor product.

In the meridional direction, let $\{t_q,\omega_q\}_{q=1}^{N_t}$ denote the Gauss--Legendre nodes and weights on $[-1,1]$. The associated Lagrange cardinal polynomials are defined by
\begin{equation}
L_q(t) \coloneqq \prod_{\substack{k=1\\ k\neq q}}^{N_t} \frac{t-t_k}{t_q-t_k}, \qquad q=1,\ldots,N_t,
\label{eq:meridional-lagrange-def}
\end{equation}
which satisfy the cardinal property $L_q(t_k)=\delta_{qk}$ for $q,k=1,\ldots,N_t$. In the azimuthal direction, we introduce $2N_\theta$ equispaced nodes $\theta_l=l\pi/N_\theta$ for $l=0,\ldots,2N_\theta-1$ on $[0,2\pi)$. The associated trigonometric cardinal functions are defined by
\begin{equation}
\Lambda_l(\theta)=\frac{1}{2N_\theta}\left[1+2\sum_{k=1}^{N_\theta-1}\cos\bigl(k(\theta-\theta_l)\bigr)+\cos\bigl(N_\theta(\theta-\theta_l)\bigr)\right], \qquad l=0,\ldots,2N_\theta-1,
\label{eq:trig-cardinal-func}
\end{equation}
which satisfy $\Lambda_l(\theta_m)=\delta_{lm}$ for $l,m=0,\ldots,2N_\theta-1$. These nodes and basis functions are shared by all scatterers.

Using trigonometric interpolation in the azimuthal direction and polynomial interpolation in the meridional direction, we approximate the density $\phi^j$ on $\Gamma_j$ by
\begin{equation}
\phi ^j(\theta ,t)\approx \sum_{l=0}^{2N_\theta-1}{\sum_{q=1}^{N_t}{\phi _{lq}^{j}\Lambda _l(\theta )L_q(t),}}
 \label{eq:tensor-product-interpolation}
\end{equation}
Substituting the tensor-product interpolant~\eqref{eq:tensor-product-interpolation} into~\eqref{eq:parametric-bie} and collocating at $\boldsymbol{x}_{mp}^{i}=\boldsymbol{x}_i(\theta_m,t_p)$ for $m=0,\ldots,2N_{\theta}-1$ and $p=1,\ldots,N_t$ gives
\begin{equation}
\frac{1}{2}\phi _{mp}^{i}+\sum_{j=1}^{N_s}{\sum_{l=0}^{2N_\theta-1}{\sum_{q=1}^{N_t}{\left( D_{mp,lq}^{ij}-\mathrm{i}\eta S_{mp,lq}^{ij} \right) \phi _{lq}^{j}}}}=g\bigl( \boldsymbol{x}_{mp}^{i} \bigr),
	\label{eq:collocated-discrete-system}
\end{equation}
where the interaction coefficients are defined by
\begin{equation}
	S_{mp,lq}^{ij}=\mathcal{S}_{ij}[\Lambda_lL_q](\theta_m,t_p), \qquad D_{mp,lq}^{ij}=\mathcal{D}_{ij}[\Lambda_lL_q](\theta_m,t_p). \label{eq:interaction-matrix-entries}
\end{equation}
Define the interaction matrices
\begin{equation}
	\mathbb{S}_{ij}=[S_{mp,lq}^{ij}], \qquad \mathbb{D}_{ij}=[D_{mp,lq}^{ij}],
\end{equation}
both of size $2N_\theta{N_t}\times 2N_\theta{N_t}$ and the local density and  right-hand-side vectors
\begin{equation}
	\boldsymbol{\Phi}^{j}=[\phi_{lq}^{j}]\in\mathbb{C}^{2N_\theta{N_t}}, \qquad \boldsymbol{g}^{i}=[g(\boldsymbol{x}_{mp}^{i})]\in\mathbb{C}^{2N_\theta{N_t}}.
\end{equation}
The collocation equations~\eqref{eq:collocated-discrete-system} can then be written as
\begin{equation}
	\frac{1}{2}\boldsymbol{\Phi}^{i}+\sum_{j=1}^{N_s}\left(\mathbb{D}_{ij}-\mathrm{i}\eta\mathbb{S}_{ij}\right)\boldsymbol{\Phi}^{j}=\boldsymbol{g}^{i}, \qquad i=1,\ldots,N_s. \label{eq:block-discrete-system}
\end{equation}
The coupled system~\eqref{eq:block-discrete-system} takes the global form
\begin{equation}
	\left(\frac{1}{2}\mathbb{I}+\mathbb{D}-\mathrm{i}\eta\mathbb{S}\right)\boldsymbol{\Phi}=\boldsymbol{g}, \label{eq:global-discrete-system}
\end{equation}
where $\mathbb{I}$ is the $2N_\theta N_tN_s\times 2N_\theta N_tN_s$ identity matrix, 
\begin{equation}\label{eq:global-discrete-vectors}
\begin{split}
    	\mathbb{S}=&[\mathbb{S}_{ij}]_{i,j=1}^{N_s}, \qquad \mathbb{D}=[\mathbb{D}_{ij}]_{i,j=1}^{N_s},\\
        \boldsymbol{\Phi}=&\bigl[(\boldsymbol{\Phi}^{1})^{\top},\ldots,(\boldsymbol{\Phi}^{N_s})^{\top}\bigr]^{\top}, \qquad \boldsymbol{g}=\bigl[(\boldsymbol{g}^{1})^{\top},\ldots,(\boldsymbol{g}^{N_s})^{\top}\bigr]^{\top}. 
\end{split}
\end{equation}
are the global block matrices and vectors, respectively.

\section{High-order quadrature}\label{sec4}
In this section, we develop high-order quadrature rules for the evaluation of the interaction matrices introduced in Section~\ref{sec3}. According to the locations and geometry of the target and source surfaces, the corresponding integrals are classified as non-singular, singular, or nearly singular. We first describe the standard tensor-product high-order quadrature for non-singular integrals and then present a unified high-order quadrature framework for singular and nearly singular integrals.

\subsection{Quadrature for non-singular integrals}
\label{subsec:nonsingular}

For well-separated surfaces $\Gamma_i$ and $\Gamma_j$ ($i\neq j$), the kernels $S_{ij}$ and $D_{ij}$ are smooth in the source variables on $[0,2\pi]\times[-1,1]$. We therefore evaluate the interaction coefficients in~\eqref{eq:interaction-matrix-entries} using a tensor-product quadrature rule that combines the $2N_\theta$-point trapezoidal rule in $\theta'$ with a $N_t$-point Gauss--Legendre rule in $t'$. More precisely,  let $\{t_q, \omega_q\}_{q=1}^{N_t}$ be the Gauss--Legendre points and weights in $[-1,1]$. The tensor-product quadrature rule gives
\begin{align}
	S_{mp,lq}^{ij} &\approx\frac{\pi}{N_\theta}\sum_{k=0}^{2N_\theta-1}\sum_{r=1}^{N_t}S_{ij}\bigl(\theta_m,t_p;\theta_k,t_r\bigr)\Lambda_l(\theta_k)L_q(t_r)J_j(t_r)\omega_r, \label{eq:single-layer-tensor-quadrature}\\
	D_{mp,lq}^{ij} &\approx\frac{\pi}{N_\theta}\sum_{k=0}^{2N_\theta-1}\sum_{r=1}^{N_t}D_{ij}\bigl(\theta_m,t_p;\theta_k,t_r\bigr)\Lambda_l(\theta_k)L_q(t_r)J_j(t_r)\omega_r. \label{eq:double-layer-tensor-quadrature}
\end{align}
Using the cardinal property
\begin{equation}
	\Lambda_l(\theta_k)=\delta_{lk}, \qquad L_q(t_r)=\delta_{qr}, \label{eq:cardinal-basis-property}
\end{equation}
of the basis functions in~\eqref{eq:single-layer-tensor-quadrature} and~\eqref{eq:double-layer-tensor-quadrature} yields high-order approximation
\begin{align}
	S_{mp,lq}^{ij} \approx\frac{\pi}{N_\theta}S_{ij}\bigl(\theta_m,t_p;\theta_l,t_q\bigr)J_j(t_q)\omega_q, \quad
	D_{mp,lq}^{ij} \approx\frac{\pi}{N_\theta}D_{ij}\bigl(\theta_m,t_p;\theta_l,t_q\bigr)J_j(t_q)\omega_q.\label{eq:double-layer-collapsed}
\end{align}

\subsection{Quadrature for singular and nearly singular integrals}
\label{subsec:singular-and-nearly}
Singular self-interactions and nearly singular interactions between distinct surfaces are treated within the same quadrature framework.  By using the axisymmetric geometry of the scatterers, the surface integrals are decomposed into azimuthal and meridional integrals. Then, the azimuthal integrals are evaluated using modal formulas and the meridional integrals are evaluated using a composite quadrature rule based on generalized log orthogonal functions (GLOFs).

\subsubsection{Closest-point parameter and interaction classification}
\label{subsubsec:closest-point-classification}
\begin{figure}[htbp]
		\centering
		\begin{subfigure}[b]{0.5\textwidth}
			\centering
			\includegraphics[width=\linewidth]{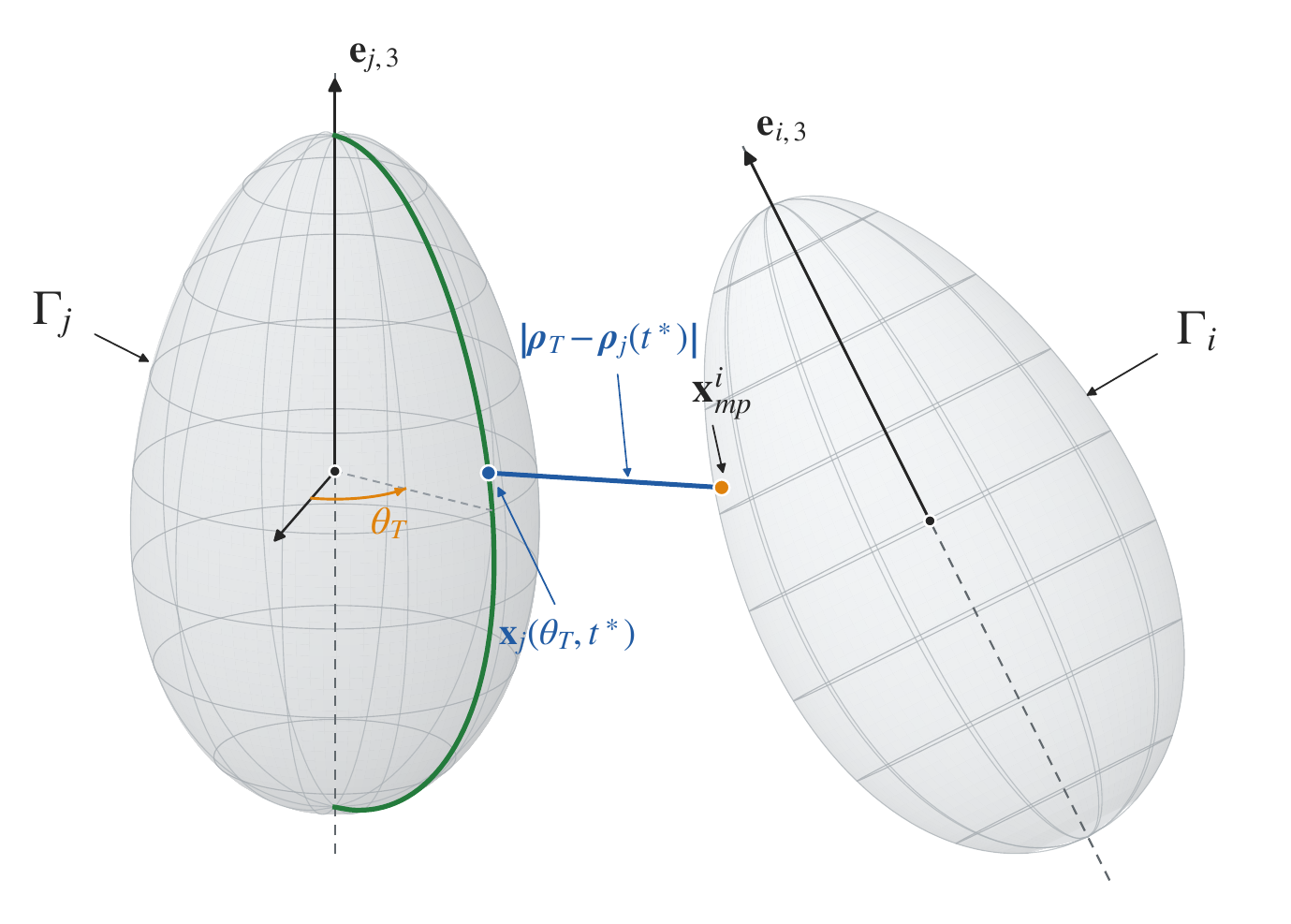}
			\caption{Three-dimensional geometry.}
			\label{fig:closest-point-3d}
		\end{subfigure}\hfill
		\begin{subfigure}[b]{0.26\textwidth}
			\centering
			\includegraphics[width=\linewidth]{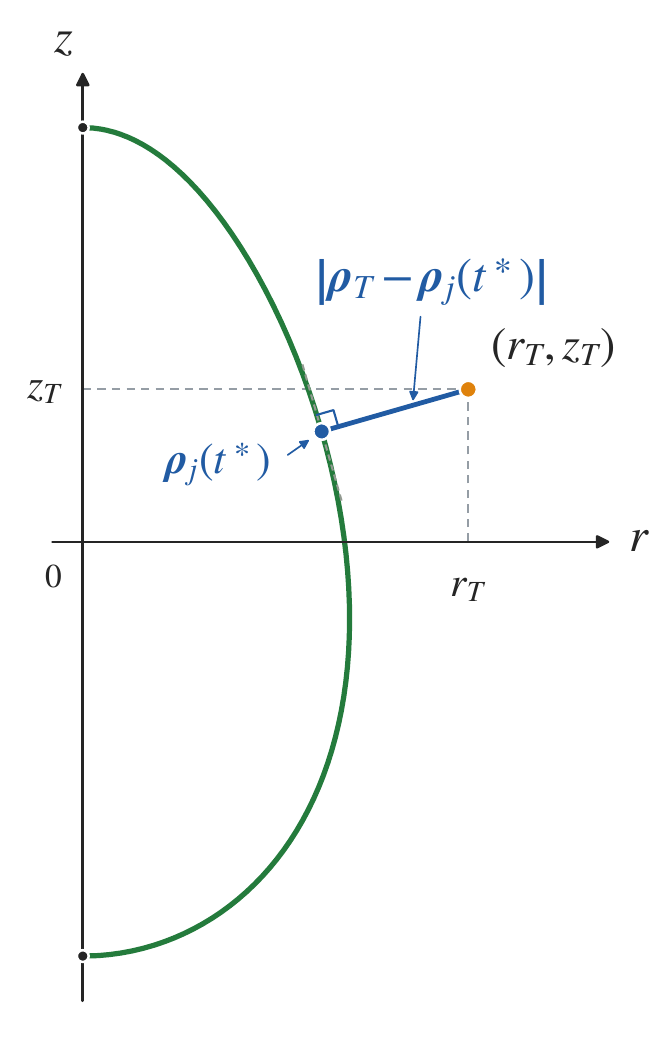}
			\caption{Meridional plane.}
			\label{fig:closest-point-2d}
		\end{subfigure}
		\caption{Closest-point search for scatterers with nonparallel axes of revolution.}
		\label{fig:closest-point-meridian}
	\end{figure}

Fix a target node $\boldsymbol{x}_{mp}^{i}$ on $\Gamma_i$ and consider its interaction with the source surface $\Gamma_j$. The local coordinates of the target node $\boldsymbol{x}_{mp}^{i}$ in the local coordinate system $\{\boldsymbol{c}_j,  \mathbf{e}_{j,1},\mathbf{e}_{j,2},\mathbf{e}_{j,3}\}$ corresponding to the surface $\Gamma_j$ are given by
\begin{equation}
x_T=(\boldsymbol{x}_{mp}^{i}-\boldsymbol{c}_j)\cdot\mathbf{e}_{j,1}, \qquad y_T=(\boldsymbol{x}_{mp}^{i}-\boldsymbol{c}_j)\cdot\mathbf{e}_{j,2}, \qquad z_T=(\boldsymbol{x}_{mp}^{i}-\boldsymbol{c}_j)\cdot\mathbf{e}_{j,3},
\end{equation}
and the corresponding cylindrical coordinates are $(r_T,\theta_T,z_T)$, see Fig. \ref{fig:closest-point-meridian}, where
\begin{equation}\label{localcylcoord}
	r_T=\sqrt{x_T^2+y_T^2}, \qquad \theta_T=\operatorname{Arg}(x_T+\mathrm{i}y_T).
\end{equation}
Using the local cylindrical coordinates, the distance between the target and a source point can be written as
\begin{equation}\label{eq:source-target-distance}
    \begin{split}
        \left|\boldsymbol{x}_{mp}^{i}-\boldsymbol{x}_j(\theta',t')\right|^2
	=&r_T^2+r_j(t')^2-2r_T r_j(t')\cos(\theta'-\theta_T)+\bigl(z_T-z_j(t')\bigr)^2\\
    =&[r_T-r_j(t')]^2+\bigl(z_T-z_j(t')\bigr)^2+2r_T r_j(t')[1-\cos(\theta'-\theta_T)]\\
    =&|\boldsymbol{\rho}_T-\boldsymbol{\rho}_j(t')|^2+4r_T r_j(t')\sin^2\frac{\theta'-\theta_T}{2},
    \end{split}
\end{equation}
where $\boldsymbol{\rho}_T=(r_T, z_T)$.
For any fixed $t'\in (-1,1)$, the minimum distance is attained at $\theta'=\theta_T$. Minimizing over the azimuthal variable gives
\begin{equation}
|\boldsymbol{\rho}_T-\boldsymbol{\rho}_j(t')|^2=\min_{\theta'\in[0,2\pi)}\left|\boldsymbol{x}_{mp}^{i}-\boldsymbol{x}_j(\theta',t')\right|^2. \label{eq:meridional-distance}
\end{equation}
The closest-point parameter is determined by
\begin{equation}
	t^\ast\in\operatorname*{arg\,min}_{t'\in[-1,1]}|\boldsymbol{\rho}_T-\boldsymbol{\rho}_j(t')|^2. \label{eq:closest-point-parameter}
\end{equation}
Figure~\ref{fig:closest-point-3d} shows the three-dimensional closest-point geometry, while Fig.~\ref{fig:closest-point-2d} shows its representation in the meridional plane. For self-interactions $(i=j)$, the closest point is the target itself, giving $t^\ast=t_p$ and $|\boldsymbol{\rho}_T-\boldsymbol{\rho}_j(t^\ast)|=0$, and the corresponding integrals are singular. For interactions between different surfaces $(i\neq j)$, the minimum distance is positive. We compute $t^\ast$ using the Newton iteration, initialized at the Gauss--Legendre collocation points with the smallest sampled value of $|\boldsymbol{\rho}_T-\boldsymbol{\rho}_j(t')|^2$.

To determine whether a non-self-interaction requires specialized quadrature, we introduce the dimensionless proximity indicator
\begin{equation}
	\mu^\ast=\frac{|\boldsymbol{\rho}_T-\boldsymbol{\rho}_j(t^\ast)|^2}{2r_T r_j(t^\ast)}, \label{eq:proximity-indicator}
\end{equation}
provided that $r_T r_j(t^\ast)>0$. When $r_T r_j(t^\ast)=0$, we directly apply the standard tensor-product quadrature. This indicator measures the closest-point separation relative to the local radial length scale $\sqrt{r_T r_j(t^\ast)}$, with smaller values indicating closer proximity.  Its significance follows from the angular dependence of the source--target distance at $t'=t^\ast$,
\begin{equation}
	\left|\boldsymbol{x}_{mp}^{i}-\boldsymbol{x}_j(\theta',t^\ast)\right|^2=2r_T r_j(t^\ast)\left[\mu^\ast+1-\cos(\theta'-\theta_T)\right]. \label{eq:distance-at-closest-point}
\end{equation}
The nearest complex zeros of this squared distance occur at
\begin{equation}
	\theta'=\theta_T\pm\mathrm{i}\operatorname{arcosh}(1+\mu^\ast). \label{eq:angular-complex-singularities}
\end{equation}
As $\mu^\ast$ decreases, these zeros approach the real angular axis, giving rise to nearby kernel singularities and slowing the convergence of the periodic trapezoidal rule. We therefore classify the interaction as nearly singular when
\begin{equation}
	\mu^\ast\leq\mu_{\mathrm{near}}, \label{eq:near-singular-criterion}
\end{equation}
where $\mu_{\mathrm{near}}$ is a prescribed threshold selected empirically for the discretization and accuracy requirements. The indicator $\mu^\ast$ serves as a geometric screening criterion for potentially underresolved interactions. When $\mu^\ast\leq\mu_{\mathrm{near}}$, specialized quadrature is applied in both parameter directions: modal integration resolves the azimuthal dependence, while splitting the meridional interval at $t^\ast$ and applying composite Gauss--GLOFs quadrature resolves the rapid meridional variation. Otherwise, the standard tensor-product rule is used. Since the indicator does not explicitly account for the meridional resolution, the effectiveness of the selected threshold is assessed numerically for the geometries and discretizations considered here.


\subsubsection{Kernel decomposition and azimuthal integration}
\label{subsubsec:kernel-decomposition-azimuthal-integration}
For the singular and nearly singular interactions identified above, the interaction coefficients to be evaluated are
\begin{align}
	S_{mp,lq}^{ij} &= \int_{-1}^{1}\int_0^{2\pi}S_{ij}(\theta_m,t_p;\theta',t')\Lambda_l(\theta')L_q(t')J_j(t')\,\mathrm{d}\theta'\mathrm{d}t', \label{eq:single-layer-interaction-integral}\\
	D_{mp,lq}^{ij} &= \int_{-1}^{1}\int_0^{2\pi}D_{ij}(\theta_m,t_p;\theta',t')\Lambda_l(\theta')L_q(t')J_j(t')\,\mathrm{d}\theta'\mathrm{d}t'. \label{eq:double-layer-interaction-integral}
\end{align}
We first decompose the kernels into singular and regular components and then evaluate the azimuthal integrals of the singular components using modal formulas.

Denote by $R_{mp}^{ij}(\theta',t')=|\boldsymbol{x}_{mp}^{i}-\boldsymbol{x}_j(\theta',t')|$, the single-layer kernel becomes
\begin{equation}
	S_{ij}(\theta_m,t_p;\theta',t')=\frac{\mathrm{e}^{\mathrm{i}\kappa R_{mp}^{ij}}}{4\pi R_{mp}^{ij}}=\frac{\cos(\kappa R_{mp}^{ij})}{4\pi R_{mp}^{ij}}+\mathrm{i}\frac{\sin(\kappa R_{mp}^{ij})}{4\pi R_{mp}^{ij}}.
\end{equation}
The first term contains the $1/R_{mp}^{ij}$ singularity, whereas the second term extends smoothly to $R_{mp}^{ij}=0$, since
\begin{equation*}
	\frac{\sin(\kappa R_{mp}^{ij})}{R_{mp}^{ij}}=\kappa-\frac{\kappa^3(R_{mp}^{ij})^2}{6}+O((R_{mp}^{ij})^4), \qquad R\to0.
\end{equation*}
We therefore write $S_{ij}=S_{ij}^{\mathrm{sing}}+S_{ij}^{\mathrm{reg}}$, where
\begin{equation}
	S_{ij}^{\mathrm{sing}}(\theta_m,t_p;\theta',t')=\frac{\cos(\kappa R_{mp}^{ij})}{4\pi R_{mp}^{ij}}, \qquad S_{ij}^{\mathrm{reg}}(\theta_m,t_p;\theta',t')=\mathrm{i}\frac{\sin(\kappa R_{mp}^{ij})}{4\pi R_{mp}^{ij}}. \label{eq:single-layer-kernel-splitting}
\end{equation}
For the double-layer kernel in \eqref{eq:param-double-kernel}, we have decomposition:
\begin{equation*}
	\begin{split}
	    D_{ij}(\theta_m,t_p;\theta',t')=&\frac{\mathrm{e}^{\mathrm{i}\kappa R_{mp}^{ij}}(1-\mathrm{i}\kappa R_{mp}^{ij})(\boldsymbol{x}_{mp}^{i}-\boldsymbol{x}_j(\theta',t'))\cdot\boldsymbol{n}_{\boldsymbol{x}_j}}{4\pi (R_{mp}^{ij})^3}\\
        =&D_{ij}^{\mathrm{sing}}(\theta_m,t_p;\theta',t')+D_{ij}^{\mathrm{reg}}(\theta_m,t_p;\theta',t').
	\end{split}
\end{equation*}
with
\begin{align}
	D_{ij}^{\mathrm{sing}} (\theta_m,t_p;\theta',t')&= \frac{[\cos(\kappa R_{mp}^{ij})+\kappa R_{mp}^{ij}\sin(\kappa R_{mp}^{ij})](\boldsymbol{x}_{mp}^{i}-\boldsymbol{x}_j(\theta',t'))\cdot\boldsymbol{n}_{\boldsymbol{x}_j}}{4\pi R^3},\label{eq:double-layer-kernel-splitting-sing}\\
	D_{ij}^{\mathrm{reg}}(\theta_m,t_p;\theta',t') &= \mathrm{i}\frac{[\sin(\kappa R_{mp}^{ij})-\kappa R_{mp}^{ij}\cos(\kappa R_{mp}^{ij})](\boldsymbol{x}_{mp}^{i}-\boldsymbol{x}_j(\theta',t'))\cdot\boldsymbol{n}_{\boldsymbol{x}_j}}{4\pi (R_{mp}^{ij})^3}. \label{eq:double-layer-kernel-splitting-reg}
\end{align}
The regularity of the second component follows from
\begin{equation*}
	\frac{\sin(\kappa R_{mp}^{ij})-\kappa R_{mp}^{ij}\cos(\kappa R_{mp}^{ij})}{(R_{mp}^{ij})^3}=\frac{\kappa^3}{3}-\frac{\kappa^5(R_{mp}^{ij})^2}{30}+O((R_{mp}^{ij})^4), \qquad R_{mp}^{ij}\to0.
\end{equation*}
The geometric factor $(\boldsymbol{x}_{mp}^{i}-\boldsymbol{x}_j(\theta',t'))\cdot\boldsymbol{n}_{\boldsymbol{x}_j}$ is smooth and, for self-interactions on a smooth surface, is $O((R_{mp}^{ij})^2)$ as $R_{mp}^{ij}\to0$. Together with the expansion above, this shows that $D_{ij}^{\mathrm{reg}}$ extends smoothly to the diagonal. The same kernel decompositions are used for nearly singular interactions between distinct surfaces, where the singular components remain regular but vary rapidly near the closest source point.

Correspondingly, the interaction coefficients are decomposed as
\begin{equation}
	S_{mp,lq}^{ij}=S_{mp,lq}^{ij,\mathrm{sing}}+S_{mp,lq}^{ij,\mathrm{reg}}, \qquad D_{mp,lq}^{ij}=D_{mp,lq}^{ij,\mathrm{sing}}+D_{mp,lq}^{ij,\mathrm{reg}}. \label{eq:interaction-coefficient-splitting}
\end{equation}
Here, the singular and regular contributions are obtained by integrating the corresponding kernel components against the basis functions. The regular contributions are evaluated using the standard tensor-product quadrature, giving
\begin{align}
	S_{mp,lq}^{ij,\mathrm{reg}} \approx \frac{\pi}{N_\theta}S_{ij}^{\mathrm{reg}}(\theta_m,t_p;\theta_l,t_q)J_j(t_q)\omega_q, \quad
	D_{mp,lq}^{ij,\mathrm{reg}} \approx \frac{\pi}{N_\theta}D_{ij}^{\mathrm{reg}}(\theta_m,t_p;\theta_l,t_q)J_j(t_q)\omega_q. \label{eq:regular-interaction-quadrature}
\end{align}
At coincident source and target nodes, the regular kernel values are defined by their limits and the stable calculation may resort to high-order Taylor expansion.

For the singular contributions $\{S_{mp,lq}^{ij,\mathrm{sing}}, D_{mp,lq}^{ij,\mathrm{sing}}\}$,  we first evaluate the azimuthal integrals.
Define the azimuthally integrated singular kernels 
\begin{align}
	\widetilde{S}_{m,p,l}^{ij}(t') &:= \int_0^{2\pi}S_{ij}^{\mathrm{sing}}(\theta_m,t_p;\theta',t')\Lambda_l(\theta')\,\mathrm{d}\theta', \label{eq:single-layer-azimuthal-integral}\\
	\widetilde{D}_{m,p,l}^{ij}(t') &:= \int_0^{2\pi}D_{ij}^{\mathrm{sing}}(\theta_m,t_p;\theta',t')\Lambda_l(\theta')\,\mathrm{d}\theta', \label{eq:double-layer-azimuthal-integral}
\end{align}
and the angular difference and the basis offset
\begin{equation}
	\alpha=\theta'-\theta_T, \qquad \Delta_{Tl}=\theta_T-\theta_l,
\end{equation}
where $\theta_T$ is defined in \eqref{localcylcoord}.
Using the identity $2\cos\theta=\mathrm{e}^{\mathrm{i}\theta}+\mathrm{e}^{-\mathrm{i}\theta}$ and $\theta_T+\alpha-\theta_l=\alpha+\Delta_{Tl}$, we rewrite~\eqref{eq:trig-cardinal-func} as
\begin{equation}
	\begin{aligned}
		\Lambda_l(\theta')&=\Lambda_l(\theta_T+\alpha)=\frac{1}{2N_\theta}\left[1+2\sum_{k=1}^{N_\theta-1}\cos\bigl(k(\alpha+\Delta_{Tl})\bigr)+\cos\bigl(n(\alpha+\Delta_{Tl})\bigr)\right]\\
		&=\frac{1}{2N_\theta}\sum_{\nu=-N_\theta}^{N_\theta}c_\nu\mathrm{e}^{\mathrm{i}\nu\Delta_{Tl}}\mathrm{e}^{\mathrm{i}\nu\alpha},
	\end{aligned}
	\label{eq:shifted-angular-basis}
\end{equation}
where
\begin{equation}
	c_\nu=\begin{cases}\dfrac{1}{2}, & \nu=\pm N_\theta,\\[2mm]1, & |\nu|<N_\theta.\end{cases}
\end{equation}
Using the shifted angular variable, we write 
\begin{equation}\label{Ralpha}
R_{mp}^i(\alpha, t')=|\boldsymbol{x}_{mp}^{i}-\boldsymbol{x}_j(\theta_T+\alpha,t')|
\end{equation}
Define the smooth factors in~\eqref{eq:single-layer-kernel-splitting} and~\eqref{eq:double-layer-kernel-splitting-sing} by
\begin{equation}\label{twosingularkernel}
\begin{split}
    F_1(\alpha,t')=&\cos\bigl(\kappa R_{mp}^i(\alpha,t')\bigr), \\
    F_2(\alpha,t')=&\cos\bigl(\kappa R_{mp}^i(\alpha,t')\bigr)+\kappa R_{mp}^i(\alpha,t')\sin\bigl(\kappa R_{mp}^i(\alpha,t')\bigr).
\end{split}
\end{equation}
Since both factors are smooth and $2\pi$-periodic in $\alpha$, we approximate them by truncated Fourier expansions
\begin{equation}
	F_n(\alpha,t')\approx\sum_{k=-K}^{K}\widehat{F}_{n,k}(t')\mathrm{e}^{\mathrm{i}k\alpha}, \qquad n=1,2, \label{eq:smooth-factor-fourier-expansion}
\end{equation}
where $K$ is the truncation order and
\begin{equation}
	\widehat{F}_{n,k}(t')=\frac{1}{2\pi}\int_0^{2\pi}F_n(\alpha,t')\mathrm{e}^{-\mathrm{i}k\alpha}\,\mathrm{d}\alpha, \qquad n=1,2.
\end{equation}
These coefficients are approximated on an equi-spaced angular grid using the fast Fourier transform (FFT). Therefore,  the Fourier interpolation 
\begin{equation}\label{FourierIntepolation}
    \mathcal I_K^{\alpha}[F_n](\alpha,t')=\sum_{k=-K}^{K}\widetilde F_k(t^{\prime})\mathrm{e}^{\mathrm{i}k\alpha},\quad \widetilde F_k(t^{\prime})=\frac{1}{2K+1}\sum_{j=0}^{2K}F(\alpha_j,t^{\prime})e^{-ik\alpha_j},
\end{equation}
is actually used to approximate $F_n(\alpha,t')$ where $\alpha_j=2j\pi/(2K+1)$ for $j=0,1,\cdots, 2K$.

With the target held fixed, the geometric factor in the double-layer kernel satisfies
\begin{equation}
	\frac{(\boldsymbol{x}-\boldsymbol{y})\cdot\boldsymbol{n}_{\boldsymbol{y}}}{R^3}=\frac{\partial}{\partial\boldsymbol{n}_{\boldsymbol{y}}}\left(\frac{1}{R}\right).
\end{equation}
Substituting the basis representation~\eqref{eq:shifted-angular-basis} and the Fourier expansions~\eqref{eq:smooth-factor-fourier-expansion} into the azimuthal integrals gives
\begin{align}
	\widetilde{S}_{m,p,l}^{ij}(t') &\approx\frac{1}{8\pi N_\theta}\sum_{\nu=-N_\theta}^{N_\theta}c_\nu\mathrm{e}^{\mathrm{i}\nu\Delta_{Tl}}\sum_{k=-K}^{K}\widehat{F}_{1,k}(t')\int_0^{2\pi}\frac{\mathrm{e}^{\mathrm{i}(\nu+k)\alpha}}{R_{mp}^i(\alpha,t')}\,\mathrm{d}\alpha, \label{eq:single-layer-angular-mode-integral}\\
	\widetilde{D}_{m,p,l}^{ij}(t') &\approx\frac{1}{8\pi N_\theta}\sum_{\nu=-N_\theta}^{N_\theta}c_\nu\mathrm{e}^{\mathrm{i}\nu\Delta_{Tl}}\sum_{k=-K}^{K}\widehat{F}_{2,k}(t')\int_0^{2\pi}\mathrm{e}^{\mathrm{i}(\nu+k)\alpha}\frac{\partial}{\partial\boldsymbol{n}_{\boldsymbol{y}}}\left(\frac{1}{R_{mp}^i(\alpha,t')}\right)\,\mathrm{d}\alpha. \label{eq:double-layer-angular-mode-integral}
\end{align}
Here, periodicity allows the shifted integration interval to be replaced by $[0,2\pi]$.

To evaluate the angular integrals in \eqref{eq:single-layer-angular-mode-integral}-\eqref{eq:double-layer-angular-mode-integral}, define
\begin{equation}
	\sigma_j(t')=\frac{r_T^2+r_j(t')^2+[z_T-z_j(t')]^2}{2r_T r_j(t')},
\end{equation}
for $r_T r_j(t')>0$. Then, the distance can be rewritten as
\begin{equation}
	R_{mp}^{ij}(\alpha,t')^2=2r_T r_j(t')\left[\sigma_j(t')-\cos\alpha\right], \label{eq:shifted-distance}
\end{equation}
 and we have
\begin{equation}
	\begin{aligned}
\int_0^{2\pi}\frac{\mathrm{e}^{\mathrm{i}k\alpha}\mathrm{d}\alpha}{R_{mp}^{ij}(\alpha,t')} &= \frac{1}{\sqrt{2r_T r_j(t')}}\int_0^{2\pi}\frac{\mathrm{e}^{\mathrm{i}k\alpha}\mathrm{d}\alpha}{\sqrt{\sigma_j(t')-\cos\alpha}}=\frac{2}{\sqrt{2r_T r_j(t')}}\int_0^\pi\frac{\cos(k\alpha)\mathrm{d}\alpha}{\sqrt{\sigma_j(t')-\cos\alpha}}.
	\end{aligned}
	\label{eq:mode-cosine-integral}
\end{equation}
as the sine contribution vanishes due  to the fact that the distance $R_{mp}^i(\alpha,t')$ is even in $\alpha$. Note that the half degree Legendre function of the second kind has the integral representation
\begin{equation}
	Q_{k-\frac12}(x)=\frac{1}{\sqrt{2}}\int_0^\pi\frac{\cos(k\alpha)}{\sqrt{x-\cos\alpha}}\,\mathrm{d}\alpha, \qquad\forall x>1,\;\; k\in\mathbb{Z}. \label{eq:legendre-integral-representation}
\end{equation}
Combining~\eqref{eq:mode-cosine-integral} and~\eqref{eq:legendre-integral-representation} yields
\begin{equation}
	\int_0^{2\pi}\frac{\mathrm{e}^{\mathrm{i}(\nu+k)\alpha}}{R_{mp}^{ij}(\alpha,t')}\,\mathrm{d}\alpha=\frac{2}{\sqrt{r_T r_j(t')}}Q_{\nu+k-\frac12}\bigl(\sigma_j(t')\bigr), \qquad \sigma_j(t')>1. \label{eq:legendre-mode}
\end{equation}
The numerical evaluation of $Q_{\nu+k-\frac12}$ is described in \ref{app:legendre-evaluation}.

For the double-layer integral \eqref{eq:double-layer-angular-mode-integral}, we differentiate~\eqref{eq:legendre-mode} with respect to the source normal while holding the target fixed. The radial and axial components of the source normal are
\begin{equation}
	n_{r,j}(t')=\frac{z_j'(t')}{|\boldsymbol{\rho}_j'(t')|}, \qquad n_{z,j}(t')=-\frac{r_j'(t')}{|\boldsymbol{\rho}_j'(t')|}. \label{eq:source-normal-components}
\end{equation}
Differentiation under the integral sign gives
\begin{equation}
	\int_0^{2\pi}\mathrm{e}^{\mathrm{i}(\nu+k)\alpha}\frac{\partial}{\partial\boldsymbol{n}_{\boldsymbol{y}}}\left(\frac{1}{R_{mp}^i(\alpha,t')}\right)\,\mathrm{d}\alpha=\frac{2\mathscr{Q}_{\nu+k}(t')}{\sqrt{r_T r_j(t')}}, \label{eq:double-geometric-mode}
\end{equation}
where
\begin{equation}
	\mathscr{Q}_{\nu+k}(t'):=Q_{\nu+k-\frac12}'\bigl(\sigma_j(t')\bigr)\frac{\partial\sigma_j(t')}{\partial\boldsymbol{n}_{\boldsymbol{y}}}-\frac{n_{r,j}(t')}{2r_j(t')}Q_{\nu+k-\frac12}\bigl(\sigma_j(t')\bigr). \label{eq:double-modal-coefficient}
\end{equation}
The two terms arise from differentiating the Legendre function and the radial prefactor, respectively. The source-normal derivative of $\sigma_j$ is
\begin{equation}
	\begin{aligned}
		\frac{\partial\sigma_j(t')}{\partial\boldsymbol{n}_{\boldsymbol{y}}} &= n_{r,j}(t')\frac{\partial\sigma_j}{\partial r}+n_{z,j}(t')\frac{\partial\sigma_j}{\partial z}
		=n_{r,j}(t')\left[\frac{1}{r_T}-\frac{\sigma_j(t')}{r_j(t')}\right]+n_{z,j}(t')\frac{z_j(t')-z_T}{r_T r_j(t')}.
	\end{aligned}
	\label{eq:sigma-normal-derivative}
\end{equation}
Substituting the modal identities~\eqref{eq:legendre-mode} and~\eqref{eq:double-geometric-mode} into~\eqref{eq:single-layer-angular-mode-integral} and~\eqref{eq:double-layer-angular-mode-integral}, respectively, gives
\begin{align}
	\widetilde{S}_{m,p,l}^{ij}(t') &\approx\frac{1}{4\pi N_\theta\sqrt{r_T r_j(t')}}\sum_{\nu=-N_\theta}^{N_\theta}c_\nu\mathrm{e}^{\mathrm{i}\nu\Delta_{Tl}}\sum_{k=-K}^{K}\widehat{F}_{1,k}(t')Q_{\nu+k-\frac12}\bigl(\sigma_j(t')\bigr), \label{eq:single-modal-convolution}\\
	\widetilde{D}_{m,p,l}^{ij}(t') &\approx\frac{1}{4\pi N_\theta\sqrt{r_T r_j(t')}}\sum_{\nu=-N_\theta}^{N_\theta}c_\nu\mathrm{e}^{\mathrm{i}\nu\Delta_{Tl}}\sum_{k=-K}^{K}\widehat{F}_{2,k}(t')\mathscr{Q}_{\nu+k}(t'). \label{eq:double-modal-convolution}
\end{align}
These formulas provide the azimuthally integrated kernels as functions of $t'$. The remaining meridional integrals will  be evaluated using the composite Gauss--GLOFs quadrature.

\subsubsection{Composite meridional Gauss--GLOFs quadrature}
\label{subsubsec:composite-meridional-quadrature}

After azimuthal integration, the singular contributions to the interaction coefficients take the forms
\begin{align}
	S_{mp,lq}^{ij,\mathrm{sing}} &= \int_{-1}^{1}\widetilde{S}_{m,p,l}^{ij}(t')L_q(t')J_j(t')\,\mathrm{d}t',\quad
	D_{mp,lq}^{ij,\mathrm{sing}} = \int_{-1}^{1}\widetilde{D}_{m,p,l}^{ij}(t')L_q(t')J_j(t')\,\mathrm{d}t'. \label{eq:meridional-singular-integrals}
\end{align}
After azimuthal integration, the Legendre functions $Q_{m-\frac12}(\sigma_i(t'))$ exhibit a logarithmic singularity at $t'=t_p$ for self-interactions. For nearly singular interactions, the meridional integrands remain smooth and vary rapidly near $t'=t^\ast$. In both cases, we split the meridional interval at $t^\ast$ and apply Gauss--GLOFs quadrature on each subinterval. The split integrals are given by
\begin{equation}\label{eq:split-meridional-integrals}
    \begin{split}
        S_{mp,lq}^{ij,\mathrm{sing}} &= \int_{-1}^{t^\ast}\widetilde{S}_{m,p,l}^{ij}(t')L_q(t')J_j(t')\,\mathrm{d}t'+\int_{t^\ast}^{1}\widetilde{S}_{m,p,l}^{ij}(t')L_q(t')J_j(t')\,\mathrm{d}t',\\
	D_{mp,lq}^{ij,\mathrm{sing}} &= \int_{-1}^{t^\ast}\widetilde{D}_{m,p,l}^{ij}(t')L_q(t')J_j(t')\,\mathrm{d}t'+\int_{t^\ast}^{1}\widetilde{D}_{m,p,l}^{ij}(t')L_q(t')J_j(t')\,\mathrm{d}t'. 
    \end{split}
\end{equation}

\begin{figure}[H]
	\centering
	\includegraphics[width=0.9\textwidth]{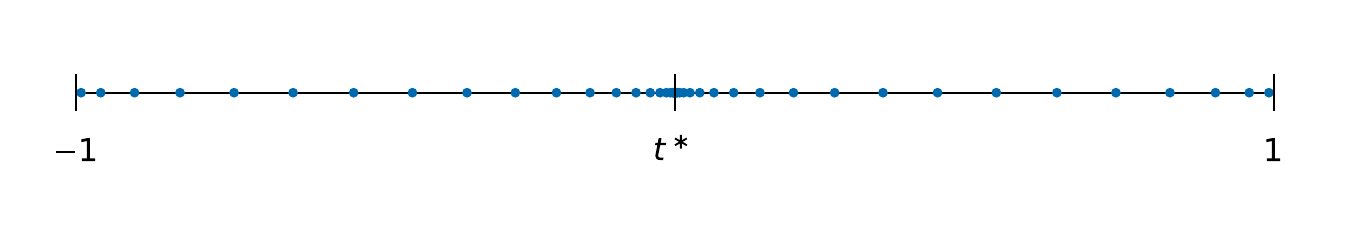}
	\caption{Distribution of the composite meridional quadrature nodes for $t^\ast=0$, $N_{\mathrm L}=24$, and $\beta=6.5$.}
	\label{fig:meridional-quadrature-nodes}
\end{figure}

With $h^-=1+t^\ast$ and $h^+=1-t^\ast$, we parameterize the two subintervals by
\begin{equation}
    t'=t^\ast-h^-s, \qquad t'=t^\ast+h^+s, \qquad s\in[0,1]. \label{eq:meridional-interval-mappings}
\end{equation}
Both mappings place the closest-point parameter at $s=0$. We then apply the Gauss--GLOFs quadrature~\cite{chen2022log} on the reference interval $[0,1]$. More specifically, let $\{x_k,w_k\}_{k=1}^{N_{\mathrm L}}$ be the Laguerre--Gauss nodes and weights associated with the weight $\mathrm{e}^{-x}$ on $[0,\infty)$. Given $\beta>-1$, define the mapped nodes and weights by
\begin{equation}
	\widehat{x}_k=\exp\left(-\frac{x_k}{\beta+1}\right), \qquad \widehat{w}_k=\frac{w_k}{\beta+1}\widehat{x}_k^{-\beta}, \qquad k=1,\ldots,N_{\mathrm L}.\label{eq:glofs-nodes-weights}
\end{equation}
The reference quadrature rule is
\begin{equation}
	\int_0^1f(s)\,\mathrm{d}s\approx\sum_{k=1}^{N_{\mathrm L}}\widehat{w}_k f(\widehat{x}_k),\label{eq:glofs-reference-quadrature}
\end{equation}
where $N_{\mathrm L}$ determines the quadrature order,  and $\beta$ controls the distribution of the mapped nodes through the exponential mapping. Applying the mappings~\eqref{eq:meridional-interval-mappings} gives the composite nodes and weights
\begin{equation}
	(\tau_k,\chi_k)=\begin{cases}\left(t^\ast-h^-\widehat{x}_k,\;h^-\widehat{w}_k\right), & 1\leq k\leq N_{\mathrm L},\\[2mm]\left(t^\ast+h^+\widehat{x}_{k-N_{\mathrm L}},\;h^+\widehat{w}_{k-N_{\mathrm L}}\right), & N_{\mathrm L}<k\leq2N_{\mathrm L}.\end{cases} \label{eq:composite-meridional-nodes-weights}
\end{equation}
in the interval $[-1, t^*]$ and $[t^*, 1]$.
An example of the distribution of the composite meridional quadrature nodes is given in Fig.~\ref{fig:meridional-quadrature-nodes}.
The singular contributions in \eqref{eq:split-meridional-integrals} are therefore approximated by
\begin{align}
	S_{mp,lq}^{ij,\mathrm{sing}} &\approx\sum_{k=1}^{2N_{\mathrm L}}\chi_k\widetilde{S}_{m,p,l}^{ij}(\tau_k)L_q(\tau_k)J_j(\tau_k), \quad
	D_{mp,lq}^{ij,\mathrm{sing}} \approx\sum_{k=1}^{2N_{\mathrm L}}\chi_k\widetilde{D}_{m,p,l}^{ij}(\tau_k)L_q(\tau_k)J_j(\tau_k). \label{eq:singular-meridional-quadrature}
\end{align}
If $t^\ast$ is an endpoint, the zero-length subinterval and its associated quadrature nodes are omitted. The quadrature order $N_{\mathrm L}$ and the parameter $\beta$ may be chosen independently for self-interactions and nearly singular interactions. Combining these approximations with the regular contributions in~\eqref{eq:regular-interaction-quadrature} gives the complete interaction coefficients. Error estimates for the singular self-interaction quadrature are given in subsection~\ref{sec:integral-error-estimation}.

	\subsection{Error estimate for the high order quadrature}\label{sec:integral-error-estimation}
	
	We now derive error estimates for the numerical evaluation of the singular integrals, i.e., the $i=j$ case. We first analyze the Fourier interpolation error in the azimuthal variable and then the Gauss--GLOFs quadrature error in the meridional variable. Combining these estimates yields the overall integration error bound.

\begin{lemma}
	\label{lem:fourier-interpolation-error}
	Suppose $g(\alpha,t^{\prime})$  is a given function such that $g(\alpha,t^{\prime})^2$ extends to a $2\pi$-periodic entire function of $\alpha$ and is bounded on each horizontal strip uniformly in $t^{\prime}\in[-1,1]$, i.e., given any $\sigma>0$ there holds
	\begin{equation}
	\label{eq:r-squared-bound}
c_{1,\sigma}:=\sup_{t^{\prime}\in[-1,1]}\sup_{|\operatorname{Im}\alpha|\le\sigma}\bigl|g^2(\alpha,t^{\prime})\bigr|<\infty.
	\end{equation}
    For fixed $\kappa>0$, set $F(\alpha,t')=\cos(\kappa g(\alpha,t')$, $\mathcal I_K^{\alpha}$ be the Fourier interpolation defined in \eqref{FourierIntepolation}. There exists a constant $C_\sigma>0$, independent of $K$, such that
	\begin{equation}
		\sup_{(\alpha,t^{\prime})\in[0,2\pi]\times[-1,1]}\left|F(\alpha,t^{\prime})-(\mathcal I_K^{\alpha}F)(\alpha,t^{\prime})\right|\le C_\sigma e^{-\sigma K}.
	\end{equation}
\end{lemma}

\begin{proof}
	Using the power series expansion of the cosine function, we have
	\begin{equation}
		\label{eq:f1-power-series}
		F(\alpha,t^{\prime})=\sum_{s=0}^{\infty}\frac{(-1)^s\kappa^{2s}}{(2s)!}\bigl[g^2(\alpha,t^{\prime})\bigr]^s.
	\end{equation}
	By assumption, $g^2$ extends to a $2\pi$-periodic entire function of $\alpha$. The series in \eqref{eq:f1-power-series} converges locally uniformly in the complex $\alpha$-plane and thus defines a $2\pi$-periodic entire extension of $F$. Fix $\sigma>0$. 
	Using the assumption \eqref{eq:r-squared-bound} in \eqref{eq:f1-power-series} gives
	\begin{equation}
		\label{eq:fourier-strip-bound}
		|F(\alpha,t^{\prime})|\le\sum_{s=0}^{\infty}\frac{\kappa^{2s}c_{1,\sigma}^{s}}{(2s)!}=\cosh\!\left(\kappa\sqrt{c_{1,\sigma}}\right).
	\end{equation}
	Substituting into  the formulation of the Fourier coefficients
	\begin{equation}
		\widehat F_k(t^{\prime})=\frac{1}{2\pi}\int_0^{2\pi}F(\alpha,t^{\prime})e^{-ik\alpha}\,\mathrm d\alpha, \qquad k\in\mathbb Z.
	\end{equation}
	and using the results \cite[(3.18)]{TrefethenWeideman2014}, we obtain
	\begin{equation}
		\label{eq:fourier-coefficient-bound}
		|\widehat F_k(t^{\prime})|\le\cosh\!\left(\kappa\sqrt{c_{1,\sigma}}\right)e^{-\sigma|k|}.
	\end{equation}
	The Fourier series of $F(\alpha,t^{\prime})$ therefore converges absolutely. 
	Subtracting the Fourier interpolation from the Fourier series and applying the triangle inequality gives, 
	\begin{equation}
		\label{eq:fourier-error-decomposition}
		\left|F(\alpha,t^{\prime})-(\mathcal I_K^{\alpha}F)(\alpha,t^{\prime})\right|\le\sum_{|k|>K}|\widehat F_k(t^{\prime})|+\sum_{k=-K}^{K}|\widehat F_k(t^{\prime})-\widetilde F_k(t^{\prime})|,
	\end{equation}
    for any real $\alpha$.
	
	On the equispaced grid, modes with $|n|\le K$ are reproduced exactly. Each mode with $|n|>K$ contributes to a single retained coefficient with magnitude $|\widehat F_n(t^{\prime})|$. The triangle inequality then gives
	\begin{equation}
		\label{eq:fourier-coefficient-error}
		\sum_{k=-K}^{K}|\widetilde F_k(t^{\prime})-\widehat F_k(t^{\prime})|\le\sum_{|n|>K}|\widehat F_n(t^{\prime})|.
	\end{equation}
	Using the estimate into \eqref{eq:fourier-error-decomposition}, and summing the geometric tail from \eqref{eq:fourier-coefficient-bound}, we obtain
	\begin{equation}
		\begin{aligned} \left|F(\alpha,t^{\prime})-(\mathcal I_K^{\alpha}F)(\alpha,t^{\prime})\right| &\le 2\sum_{|k|>K}|\widehat F_k(t^{\prime})|\le 4\cosh\!\left(\kappa\sqrt{c_{1,\sigma}}\right)\sum_{k=K+1}^{\infty}e^{-\sigma k}\\ &=\frac{4\cosh\!\left(\kappa\sqrt{c_{1,\sigma}}\right)}{e^\sigma-1}e^{-\sigma K}. \end{aligned}
	\end{equation}
	Taking the supremum over $\alpha\in[0,2\pi]$ and $t^{\prime}\in[-1,1]$ proves the lemma.
\end{proof}
	
Given $t_p$ a Gaussian point in $[-1, 1]$ and a function $f(\alpha, t')$, define the azimuthal integration operator associated with the trigonometric basis function $\Lambda_l$ by
	\begin{equation}
		(\mathcal L f)(t^{\prime})=\frac{1}{4\pi}\int_0^{2\pi}\frac{f(\alpha,t^{\prime})\Lambda_l(\theta_T+\alpha)}{R_{mp}^{jj}(\alpha,t^{\prime})}\,\mathrm d\alpha, \qquad t^{\prime}\in[-1,1]\setminus\{t_p\}.
	\end{equation}
The following error estimate holds for the approximation obtained by replacing $f(\alpha,t')$ by its Fourier interpolant.
\begin{theorem}
	\label{thm:azimuthal-integration-error}
	Assume that $\boldsymbol{\rho}_j(t^{\prime})=(r_j(t^{\prime}),z_j(t^{\prime}))\in C^1([-1,1])$, $r_j(t_p)>0$, and $|\boldsymbol{\rho}_j^{\prime}(t_p)|>0$. For  $F_1(\alpha,t')$ defined in \eqref{twosingularkernel},
	there exists a constant $C_{\mathrm{geom}}>0$ such that, given $\sigma>0$, we have
	\begin{equation}
		\left|(\mathcal L F_1)(t^{\prime})-[(\mathcal L\circ\mathcal I_K^{\theta^{\prime}})F_1](t^{\prime})\right|\le\frac{C_\sigma C_{\mathrm{geom}}}{4\pi}\left(1+\log\frac{1}{|t^{\prime}-t_p|}\right)e^{-\sigma K}
	\end{equation}
	for every integer $K\ge0$ and every $t^{\prime}\in[-1,1]\setminus\{t_p\}$, where $C_\sigma$ is the constant in Lemma~\ref{lem:fourier-interpolation-error} with $g=R$.
\end{theorem}
	
\begin{proof}
	Fix $\sigma>0$. Applying Lemma~\ref{lem:fourier-interpolation-error} with $g=R_{mp}^{jj}$ and using $|\Lambda_l|\le1$ from \eqref{eq:trig-cardinal-func}, we obtain
	\begin{equation}
		\label{eq:azimuthal-error-reduction}
		\begin{aligned} \left|(\mathcal L F_1)(t^{\prime})-[(\mathcal L\circ\mathcal I_K^{\alpha})F_1](t^{\prime})\right| &\le\frac{1}{4\pi}\int_0^{2\pi}\frac{|F_1(\alpha,t^{\prime})-(\mathcal I_K^{\alpha}F_1)(\alpha,t^{\prime})|\,|\Lambda_l(\alpha)|}{R_{mp}^{jj}(\alpha,t^{\prime})}\,\mathrm d\alpha\\ &\le\frac{C_\sigma}{4\pi}e^{-\sigma K}\int_0^{2\pi}\frac{\mathrm d\alpha}{R_{mp}^{jj}(\alpha,t^{\prime})}. \end{aligned}
	\end{equation}
	
	Denote by $h=t^{\prime}-t_p$. By differentiability, $\boldsymbol{\rho}_j(t_p+h)-\boldsymbol{\rho}_j(t_p)=h\boldsymbol{\rho}_j^{\prime}(t_p)+o(|h|)$. Since $|\boldsymbol{\rho}_j^{\prime}(t_p)|>0$ and $r_j(t_p)>0$, we can choose $\delta\in(0,1)$ with $[t_p-\delta,t_p+\delta]\subset(-1,1)$ such that, for $|h|\le\delta$,
	\begin{equation}
		\label{eq:azimuthal-local-distance-bound}
		|\boldsymbol{\rho}_j(t^{\prime})-\boldsymbol{\rho}_j(t_p)|\ge\frac{1}{2}|\boldsymbol{\rho}_j^{\prime}(t_p)|\,|h|, \qquad r_j(t^{\prime})\ge\frac{r_j(t_p)}{2}.
	\end{equation}
	For $|h|\le\delta$ and $|\alpha|\le\pi$, \eqref{eq:source-target-distance}, \eqref{eq:azimuthal-local-distance-bound} and $|\sin(\alpha/2)|\ge |\alpha|/\pi$ give
	\begin{equation}
		\label{eq:azimuthal-kernel-distance-bound}
		 (R_{mp}^{jj})^2(\alpha,t^{\prime}) =|\boldsymbol{\rho}_j(t^{\prime})-\boldsymbol{\rho}_j(t_p)|^2+4r_j(t_p) r_j(t^{\prime})\sin^2(\alpha/2)\ge\frac{1}{4}|\boldsymbol{\rho}_j^{\prime}(t_p)|^2h^2+\frac{2r_j(t_p)^2}{\pi^2}\alpha^2.
	\end{equation}
	By periodicity, the angular integral can be taken over $[-\pi,\pi]$. For $0<|h|\le\delta$, \eqref{eq:azimuthal-kernel-distance-bound} gives
	\begin{equation}
		\begin{aligned} \int_0^{2\pi}\frac{\mathrm d\alpha}{R_{mp}^{ij}(\alpha,t^{\prime})} &\le\int_{-\pi}^{\pi}\frac{\mathrm d\alpha}{\sqrt{\tfrac14|\boldsymbol{\rho}_j^{\prime}(t_p)|^2h^2+\tfrac{2r_j(t_p)^2}{\pi^2}\alpha^2}}=\frac{\sqrt{2}\,\pi}{r_j(t_p)}\operatorname{arsinh}\!\left(\frac{2\sqrt{2}\,r_j(t_p)}{|\boldsymbol{\rho}_j^{\prime}(t_p)|\,|h|}\right)\\[3pt] &\le\frac{\sqrt{2}\,\pi}{r_j(t_p)}\left[\log\!\left(1+\frac{4\sqrt{2}\,r_j(t_p)}{|\boldsymbol{\rho}_j^{\prime}(t_p)|}\right)+\log\frac{1}{|h|}\right]. \end{aligned}
	\end{equation}
	The last step follows from $\operatorname{arsinh}x\le\log(1+2x)$ for $x\ge0$ and $1+a/|h|\le(1+a)/|h|$ for $a\ge0$ and $0<|h|\le1$. Setting
	\begin{equation}
		C_{\mathrm{loc}}=\frac{\sqrt{2}\,\pi}{r_j(t_p)}\max\left\{1,\log\!\left(1+\frac{4\sqrt{2}\,r_j(t_p)}{|\boldsymbol{\rho}_j^{\prime}(t_p)|}\right)\right\},
	\end{equation}
	we obtain
	\begin{equation}
		\label{eq:azimuthal-local-geometry-bound}
		\int_0^{2\pi}\frac{\mathrm d\alpha}{R_{mp}^{jj}(\alpha,t^{\prime})}\le C_{\mathrm{loc}}\left(1+\log\frac{1}{|h|}\right), \qquad 0<|h|\le\delta.
	\end{equation}
	
	For $|h|\ge\delta$, compactness and the assumption $\boldsymbol{\rho}(t^{\prime})\ne\boldsymbol{\rho}(t_p)$ give
	\begin{equation}
		d_\delta:=\min_{|h|\ge\delta}|\boldsymbol{\rho}_j(t^{\prime})-\boldsymbol{\rho}_j(t_p)|>0.
	\end{equation}
	Since $R_{mp}^{jj}(\alpha,t^{\prime})\ge d_\delta$ in this region and $1+\log(1/|h|)\ge1-\log 2>0$, we obtain
	\begin{equation}
		\label{eq:azimuthal-far-geometry-bound}
		\int_0^{2\pi}\frac{\mathrm d\alpha}{R_{mp}^{jj}(\alpha,t^{\prime})}\le\frac{2\pi}{d_\delta}\le\frac{2\pi}{d_\delta(1-\log 2)}\left(1+\log\frac{1}{|h|}\right), \qquad |h|\ge\delta.
	\end{equation}
	Taking $C_{\mathrm{geom}}=\max\{C_{\mathrm{loc}},\,2\pi/[d_\delta(1-\log 2)]\}$, we combine \eqref{eq:azimuthal-local-geometry-bound} and \eqref{eq:azimuthal-far-geometry-bound} to obtain
	\begin{equation}
		\label{eq:azimuthal-global-geometry-bound}
		\int_0^{2\pi}\frac{\mathrm d\alpha}{R_{mp}^{jj}(\alpha,t^{\prime})}\le C_{\mathrm{geom}}\left(1+\log\frac{1}{|t^{\prime}-t_p|}\right), \qquad t^{\prime}\in[-1,1]\setminus\{t_p\}.
	\end{equation}
	The constant $C_{\mathrm{geom}}$ depends only on the geometry and the fixed target point $(x_T, y_T, z_T)$. Substituting \eqref{eq:azimuthal-global-geometry-bound} into \eqref{eq:azimuthal-error-reduction} gives the claimed estimate.
\end{proof}

	Fix $\beta>1$, and denote by $\mathcal Q_{N_{\mathrm L},\beta}$ the Gauss--GLOFs quadrature operator in \eqref{eq:glofs-reference-quadrature}, with nodes and weights given by \eqref{eq:glofs-nodes-weights}. Define the weighted norms $\|\cdot\|_j$ for $j=0,1,\ldots$ and the pseudo-derivative $\mathcal D_\beta$ by
	\begin{equation}
		\|f\|_j=\left(\int_0^1|f(s)|^2(-\log s)^j\,\mathrm ds\right)^{1/2}, \qquad \mathcal D_\beta f=sf^{\prime}(s)-\frac{\beta}{2}f(s).
	\end{equation}
	For an integer $m\ge1$, set
	\begin{equation}
		\mathcal A_\beta^m=\left\{f\in L^2(0,1):\|\mathcal D_\beta^jf\|_j<\infty,\ j=1,\ldots,m\right\}, \qquad \mathcal A_\beta^0=L^2(0,1).
	\end{equation}
	Following \cite[(2.11) and (3.7)]{chen2022log} with $\alpha=\lambda=0$, define
	\begin{equation}
		V_{N_{\mathrm L}-1}^\beta=\left\{s^{\beta/2}p(\log s):p\in\mathbb P_{N_{\mathrm L}-1}\right\},
	\end{equation}
	where $\mathbb P_{N_{\mathrm L}-1}$ denotes the space of polynomials of degree at most $N_{\mathrm L}-1$. For $f\in C((0, 1))$, its GLOFs interpolant $\mathcal I_{N_{\mathrm L}-1}^{\beta}f\in V_{N_{\mathrm L}-1}^\beta$ is defined by
	\begin{equation}
		(\mathcal I_{N_{\mathrm L}-1}^{\beta}f)(\widehat x_k)=f(\widehat x_k), \qquad k=1,\ldots,N_{\mathrm L}.
	\end{equation}
	
	\begin{lemma}[GLOFs interpolation error]
		\label{lem:glofs-interpolation-error}
		Let $N_{\mathrm L}\ge3$ and $m\ge1$ be integers, and define $\widetilde m=\min\{m,N_{\mathrm L}\}$. If $f\in C((0,1))\cap\mathcal A_\beta^m$ and $\mathcal D_\beta f\in\mathcal A_\beta^{m-1}$, define
		\begin{equation*}
			\mathcal B_{N_{\mathrm L},\beta}^{m}(f)=\left(\frac{(N_{\mathrm L}-\widetilde m)!}{(\beta+1)^{\widetilde m}(N_{\mathrm L}-1)!}\right)^{1/2}\left[\frac{\|\mathcal D_\beta^{\widetilde m}f\|_{\widetilde m-1}}{\sqrt{\beta+1}}+2\sqrt{(\beta+1)\log(N_{\mathrm L}-1)}\,\|\mathcal D_\beta^{\widetilde m}f\|_{\widetilde m}\right].
		\end{equation*}
		Then
		\begin{equation}
			\|f-\mathcal I_{N_{\mathrm L}-1}^{\beta}f\|_0\le C_{m,\beta}\mathcal B_{N_{\mathrm L},\beta}^{m}(f),
		\end{equation}
		where $C_{m,\beta}>0$ is independent of $N_{\mathrm L}$ and $f$.
	\end{lemma}
	
	This result follows directly from \cite[Theorem~3.4]{chen2022log} by setting $\alpha=\lambda=0$ and using $N_{\mathrm L}$ interpolation nodes and an approximation space of degree at most $N_{\mathrm L}-1$.
	
	\begin{theorem}
		\label{thm:glofs-quadrature-error}
		Under the assumptions of Lemma~\ref{lem:glofs-interpolation-error}, define
		\begin{equation*}
		\mathcal E_{N_{\mathrm L},\beta}^{m}(f)=\mathcal B_{N_{\mathrm L},\beta}^{m}(f)\left[1+\mathcal B_{N_{\mathrm L},\beta}^{m}(1)\right]+\|f\|_0\,\mathcal B_{N_{\mathrm L},\beta}^{m}(1).
		\end{equation*}
		Then
		\begin{equation}
			\label{eq:glofs-quadrature-error}
			\left|\int_0^1f(s)\,\mathrm ds-\mathcal Q_{N_{\mathrm L},\beta}f\right|\le C_{m,\beta}\mathcal E_{N_{\mathrm L},\beta}^{m}(f),
		\end{equation}
		where $C_{m,\beta}>0$ is independent of $N_{\mathrm L}$ and $f$.
	\end{theorem}
	
\begin{proof}
	For $P\in\mathbb P_{2N_{\mathrm L}-1}$, the substitution $s=e^{-x/(\beta+1)}$ and the exactness of Laguerre--Gauss quadrature give
	\begin{equation}
		\label{eq:glofs-quadrature-exactness}
		\int_0^1s^\beta P(\log s)\,\mathrm ds=\frac{1}{\beta+1}\int_0^\infty e^{-x}P\left(-\frac{x}{\beta+1}\right)\,\mathrm dx=\mathcal Q_{N_{\mathrm L},\beta}\bigl[s^\beta P(\log s)\bigr].
	\end{equation}
	Let $u=\mathcal I_{N_{\mathrm L}-1}^{\beta}f$ and $v=\mathcal I_{N_{\mathrm L}-1}^{\beta}1$. Since $u,v\in V_{N_{\mathrm L}-1}^\beta$, their product has the form $uv=s^\beta P(\log s)$ with $P\in\mathbb P_{2N_{\mathrm L}-2}$. At the quadrature nodes, $u=f$ and $v=1$, so $\mathcal Q_{N_{\mathrm L},\beta}f=\mathcal Q_{N_{\mathrm L},\beta}(uv)=\int_0^1u(s)v(s)\,\mathrm ds$ by \eqref{eq:glofs-quadrature-exactness}. The Cauchy--Schwarz and triangle inequalities therefore give
	\begin{equation}
		\label{eq:glofs-quadrature-interpolation-bound}
		\begin{aligned} \left|\int_0^1f(s)\,\mathrm ds-\mathcal Q_{N_{\mathrm L},\beta}f\right| &= \left|\int_0^1\bigl[f-u+u(1-v)\bigr]\,\mathrm ds\right|\\ &\le \|f-u\|_0+\bigl(\|f\|_0+\|f-u\|_0\bigr)\|1-v\|_0. \end{aligned}
	\end{equation}
	
	Since $\mathcal D_\beta^j1=(-\beta/2)^j$ and $\int_0^1(-\log s)^j\,\mathrm ds=j!$, the constant function $1$ satisfies the required weighted regularity conditions for every $m$. Substitution into the definition of $\mathcal B_{N_{\mathrm L},\beta}^{m}$ gives
	\begin{equation}
		\label{eq:glofs-constant-factor}
		\mathcal B_{N_{\mathrm L},\beta}^{m}(1)=\left(\frac{\beta}{2}\right)^{\widetilde m}\left(\frac{(N_{\mathrm L}-\widetilde m)!(\widetilde m-1)!}{(\beta+1)^{\widetilde m+1}(N_{\mathrm L}-1)!}\right)^{1/2}\left[1+2(\beta+1)\sqrt{\widetilde m\log(N_{\mathrm L}-1)}\right].
	\end{equation}
	Applying Lemma~\ref{lem:glofs-interpolation-error} to $f$ and $1$ gives $\|f-u\|_0\le C_{m,\beta}\mathcal B_{N_{\mathrm L},\beta}^{m}(f)$ and $\|1-v\|_0\le C_{m,\beta}\mathcal B_{N_{\mathrm L},\beta}^{m}(1)$. Substituting these bounds into \eqref{eq:glofs-quadrature-interpolation-bound}, we obtain
	\begin{equation}
		\begin{aligned} 
		\left| \int_0^1{f(s)\,\mathrm{d}s}-\mathcal{Q} _{N_{\mathrm{L}},\beta}f \right|&\le C_{m,\beta}\left[ \mathcal{B} _{N_{\mathrm{L}},\beta}^{m}(f)\left[ 1+\mathcal{B} _{N_{\mathrm{L}},\beta}^{m}(1) \right] +\parallel f\parallel _0\,\mathcal{B} _{N_{\mathrm{L}},\beta}^{m}(1) \right] \\
			&= C_{m,\beta}\mathcal E_{N_{\mathrm L},\beta}^{m}(f). \end{aligned}
	\end{equation}
\end{proof}
	
	\begin{rem}
		\label{rem:glofs-quadrature-superalgebraic}
		Fix $\beta>1$. Combining the definition of $\mathcal B_{N_{\mathrm L},\beta}^{m}(f)$, $\mathcal E_{N_{\mathrm L},\beta}^{m}(f)$, and \eqref{eq:glofs-quadrature-error}, we obtain, for any fixed admissible order $m\ge2$,
		\begin{equation}
			\left|\int_0^1f(s)\,\mathrm ds-\mathcal Q_{N_{\mathrm L},\beta}f\right|=O\!\left(N_{\mathrm L}^{-(m-1)/2}\sqrt{\log N_{\mathrm L}}\right), \qquad N_{\mathrm L}\to\infty.
		\end{equation}
		If the function $f$ satisfies the above regularity conditions at every finite order, then for any $p>0$, choosing an integer $m>2p+1$ yields a quadrature error of $O(N_{\mathrm L}^{-p})$, establishing superalgebraic convergence.
	\end{rem}
	
\begin{lemma}
	\label{lem:log-weighted-regularity}
	Let $m\ge1$ be an integer. On the reference interval $(0,1)$, a function $f(s)=A(s)\log s+B(s)$ with $A,B\in C^m([0,1])$ satisfies
	\begin{equation}
		\label{eq:log-weighted-regularity}
		f\in C((0,1))\cap\mathcal A_\beta^m, \qquad \mathcal D_\beta f\in\mathcal A_\beta^{m-1}.
	\end{equation}
\end{lemma}

\begin{proof}
	The pseudo-derivative satisfies
	\begin{equation}
		\mathcal D_\beta(A\log s+B)=\left(sA^{\prime}-\frac{\beta}{2}A\right)\log s+A+sB^{\prime}-\frac{\beta}{2}B.
	\end{equation}
	This identity preserves the logarithmic form with bounded coefficients through order $m$. The finiteness of the logarithmic moments then gives \eqref{eq:log-weighted-regularity}.
\end{proof}

For the self-interaction case $i=j$, consider the meridional integrand of $S_{mp,lq}^{ij,\mathrm{sing}}$ in \eqref{eq:meridional-singular-integrals}. Under the assumptions of Theorem~\ref{thm:azimuthal-integration-error}, suppose that $m\ge2$, $r_j(t),z_j(t),J_j(t)\in C^m([-1,1])$, and that $r_j(t)$ and $z_j(t)$ are real analytic near $t_p$. By the power series expansion of the cosine function in $(R_{mp}^{jj})^2$ and \cite[Theorem~3.1]{hua2026fft} with singular exponent $1$, $\widetilde{S}_{m,p,l}^{jj}(t')$ in \eqref{eq:single-layer-azimuthal-integral} admits a local logarithmic representation with analytic coefficients near $t_p$. Multiplying by $L_q(t')J_j(t')$ and using the regularity away from $t_p$, we obtain
\begin{equation}
	\label{eq:meridional-log-representation}
	\widetilde{S}_{m,p,l}^{jj}(t')L_q(t')J_j(t')=a(t')\log|t'-t_p|+b(t'), \qquad t'\in[-1,1]\setminus\{t_p\},
\end{equation}
where $a(t'),b(t')\in C^m([-1,1])$. Moreover, if $r_j(t),z_j(t),J_j(t)$ are smooth, then $a$ and $b$ can be chosen smooth.
	
Define the meridional integration operator and its quadrature approximation by
\begin{equation*}
	\mathcal M g=\int_{-1}^{1}g(t')L_q(t')J_j(t')\,\mathrm{d}t', \qquad \mathcal M_{N_{\mathrm L},\beta}g=\sum_{k=1}^{2N_{\mathrm L}}\chi_k g(\tau_k)L_q(\tau_k)J_j(\tau_k),
\end{equation*}
where $(\tau_k,\chi_k)$ are given by \eqref{eq:composite-meridional-nodes-weights} with $t^\ast=t_p$. For $i=j$, \eqref{eq:meridional-singular-integrals} and \eqref{eq:singular-meridional-quadrature} yield
\begin{equation*}
	S_{mp,lq}^{jj,\mathrm{sing}}=(\mathcal M\circ\mathcal L)F_1\approx(\mathcal M_{N_{\mathrm L},\beta}\circ\mathcal L\circ\mathcal I_K^{\theta'})F_1.
\end{equation*}
\begin{theorem}
	\label{thm:single-layer-singular-entry-error}
	Under the assumptions of Theorem~\ref{thm:azimuthal-integration-error}, suppose that the logarithmic representation in \eqref{eq:meridional-log-representation} holds with $a,b\in C^m([-1,1])$ and $m\ge2$. Set $h^\pm=1\mp t_p$ and define
	\begin{equation*}
		g^\pm(s)=\bigl(\widetilde{S}_{m,p,l}^{jj}L_qJ_j\bigr)(t_p\pm h^\pm s), \qquad s\in(0,1).
	\end{equation*}
	For any $\beta>1$ and $\sigma>0$, and all integers $K\ge0$ and $N_{\mathrm L}\ge3$, we have
	\begin{equation}
		\label{eq:single-layer-singular-total-error}
		\begin{aligned}
			\left|(\mathcal M\circ\mathcal L)F_1-(\mathcal M_{N_{\mathrm L},\beta}\circ\mathcal L\circ\mathcal I_K^{\theta'})F_1\right|
			&\le\frac{C_\sigma C_{\mathrm{geom}}\|L_qJ_j\|_\infty}{4\pi}\left[4-h^-\log h^--h^+\log h^+\right]e^{-\sigma K}\\
			&\quad+C_{m,\beta}\left[h^-\mathcal E_{N_{\mathrm L},\beta}^{m}(g^-)+h^+\mathcal E_{N_{\mathrm L},\beta}^{m}(g^+)\right].
		\end{aligned}
	\end{equation}
\end{theorem}
	
\begin{proof}
	We decompose the total error as
	\begin{equation}
		\label{eq:single-layer-error-splitting}
		(\mathcal M\circ\mathcal L)F_1-(\mathcal M_{N_{\mathrm L},\beta}\circ\mathcal L\circ\mathcal I_K^{\theta'})F_1=[(\mathcal M-\mathcal M_{N_{\mathrm L},\beta})\circ\mathcal L]F_1+\bigl[\mathcal M_{N_{\mathrm L},\beta}\circ(\mathcal L-\mathcal L\circ\mathcal I_K^{\theta'})\bigr]F_1.
	\end{equation}
	By \eqref{eq:meridional-log-representation}, we have
	\begin{equation*}
		g^\pm(s)=a(t_p\pm h^\pm s)(\log s+\log h^\pm)+b(t_p\pm h^\pm s).
	\end{equation*}
	Thus, Lemma~\ref{lem:log-weighted-regularity} ensures that $g^\pm$ satisfy the required weighted regularity conditions. Applying Theorem~\ref{thm:glofs-quadrature-error} to each subinterval yields
	\begin{equation}
		\label{eq:single-layer-meridional-error}
		\left|[(\mathcal M-\mathcal M_{N_{\mathrm L},\beta})\circ\mathcal L]F_1\right|\le C_{m,\beta}\left[h^-\mathcal E_{N_{\mathrm L},\beta}^{m}(g^-)+h^+\mathcal E_{N_{\mathrm L},\beta}^{m}(g^+)\right].
	\end{equation}
	By Theorem~\ref{thm:azimuthal-integration-error} and the positivity of the quadrature weights, we obtain
	\begin{equation*}
		\left|\bigl[\mathcal M_{N_{\mathrm L},\beta}\circ(\mathcal L-\mathcal L\circ\mathcal I_K^{\theta'})\bigr]F_1\right|\le\frac{C_\sigma C_{\mathrm{geom}}\|L_qJ_j\|_\infty}{4\pi}e^{-\sigma K}\sum_{k=1}^{2N_{\mathrm L}}\chi_k\left(1+\log\frac{1}{|\tau_k-t_p|}\right).
	\end{equation*}
	For $0<h<2$, the $2N_{\mathrm L}$th derivative of $e^{\beta x/(\beta+1)}(1-\log h+x/(\beta+1))$ is nonnegative on $[0,\infty)$. Hence the Gauss--Laguerre remainder is nonnegative, and \eqref{eq:glofs-nodes-weights} gives
	\begin{equation*}
		\sum_{k=1}^{N_{\mathrm L}}\widehat w_k\left(1-\log h+\log\frac{1}{\widehat x_k}\right)\le\frac{1}{\beta+1}\int_0^\infty e^{-x/(\beta+1)}\left(1-\log h+\frac{x}{\beta+1}\right)\,\mathrm{d}x=2-\log h.
	\end{equation*}
	Applying this bound with $h=h^\pm$ in \eqref{eq:composite-meridional-nodes-weights} and using $h^-+h^+=2$, we obtain
	\begin{equation*}
		\sum_{k=1}^{2N_{\mathrm L}}\chi_k\left(1+\log\frac{1}{|\tau_k-t_p|}\right)\le h^-(2-\log h^-)+h^+(2-\log h^+)=4-h^-\log h^--h^+\log h^+.
	\end{equation*}
	Consequently,
	\begin{equation}
		\label{eq:single-layer-angular-error}
		\left|\bigl[\mathcal M_{N_{\mathrm L},\beta}\circ(\mathcal L-\mathcal L\circ\mathcal I_K^{\theta'})\bigr]F_1\right|\le\frac{C_\sigma C_{\mathrm{geom}}\|L_qJ_j\|_\infty}{4\pi}\left[4-h^-\log h^--h^+\log h^+\right]e^{-\sigma K}.
	\end{equation}
	Combining \eqref{eq:single-layer-error-splitting}, \eqref{eq:single-layer-meridional-error}, and \eqref{eq:single-layer-angular-error} with the triangle inequality yields \eqref{eq:single-layer-singular-total-error}.
\end{proof}
	
\begin{rem}
	\label{rem:single-layer-singular-convergence}
	For fixed geometry, target point, basis functions, and $\beta>1$, Theorem~\ref{thm:single-layer-singular-entry-error} gives the total integration error
	\begin{equation*}
		O\!\left(e^{-\sigma K}+N_{\mathrm L}^{-(m-1)/2}\sqrt{\log N_{\mathrm L}}\right), \qquad K,N_{\mathrm L}\to\infty,
	\end{equation*}
	for any $\sigma>0$ and fixed admissible $m\ge2$. If $a,b\in C^\infty([-1,1])$ in \eqref{eq:meridional-log-representation}, the azimuthal integration error decays exponentially in $K$ and the meridional quadrature error decays superalgebraically in $N_{\mathrm L}$.
\end{rem}

	Similarly, define the azimuthal integration operator for the double-layer potential by
	\begin{equation*}
		(\mathcal L_D f)(t')=\frac{1}{4\pi}\int_0^{2\pi}f(\alpha,t')\frac{\partial}{\partial\boldsymbol{n}_{\boldsymbol{y}}}\left(\frac{1}{R_{mp}^{j}(\alpha,t')}\right)\Lambda_l(\theta_T+\alpha)\,\mathrm{d}\alpha, \qquad t'\ne t_p.
	\end{equation*}
	For $i=j$, it follows from \eqref{eq:double-layer-azimuthal-integral}, \eqref{twosingularkernel}, and \eqref{eq:meridional-singular-integrals} that $\widetilde{D}_{m,p,l}^{jj}(t')=(\mathcal L_D F_2)(t')$ and $D_{mp,lq}^{jj,\mathrm{sing}}=(\mathcal M\circ\mathcal L_D)F_2$.
	
	\begin{corollary}
		\label{cor:double-layer-singular-entry-error}
		Under the assumptions of Theorem~\ref{thm:single-layer-singular-entry-error}, further assume that $r_j,z_j\in C^{m+1}([-1,1])$ are real analytic near $t_p$ and $|\boldsymbol{\rho}_j'(t')|>0$ on $[-1,1]$. For any $\beta>1$ and $\sigma>0$, and all integers $K\ge0$ and $N_{\mathrm L}\ge\max\{m,3\}$, we have
		\begin{equation*}
			\left|(\mathcal M\circ\mathcal L_D)F_2-(\mathcal M_{N_{\mathrm L},\beta}\circ\mathcal L_D\circ\mathcal I_K^{\alpha})F_2\right|\le C_{\sigma,D}e^{-\sigma K}+C_{m,\beta,D}N_{\mathrm L}^{-(m-1)/2}\sqrt{\log N_{\mathrm L}},
		\end{equation*}
		where $C_{\sigma,D}$ and $C_{m,\beta,D}$ are independent of $K$ and $N_{\mathrm L}$.
	\end{corollary}
	
	\begin{proof}
		Since $F_2$ is entire in $R^2$, the argument in Lemma~\ref{lem:fourier-interpolation-error} gives a uniform interpolation error of $O(e^{-\sigma K})$. Taylor expansion and compactness yield $|(\boldsymbol{x}-\boldsymbol{y})\cdot\boldsymbol{n}_{\boldsymbol{y}}|\le C_{\mathrm{surf}}R^2$. Hence the geometric factor in $\mathcal L_D$ is bounded in magnitude by $C_{\mathrm{surf}}/R$, and the same argument as in Theorem~\ref{thm:single-layer-singular-entry-error} yields an azimuthal error of $O(e^{-\sigma K})$.
		
		Near $t_p$, the numerator of the azimuthal integrand is analytic, $2\pi$-periodic in $\alpha$, and $O(R^2)$. By \cite[Theorem~3.1]{hua2026fft} with singular exponent $3$, $\widetilde{D}_{m,p,l}^{jj}(t')$ admits a local logarithmic representation with analytic coefficients. Multiplying by $L_q(t')J_j(t')$ and using the regularity away from $t_p$, we obtain a logarithmic representation with $C^m$ coefficients. The argument in Theorem~\ref{thm:single-layer-singular-entry-error} and Remark~\ref{rem:glofs-quadrature-superalgebraic} then gives a meridional error of $O(N_{\mathrm L}^{-(m-1)/2}\sqrt{\log N_{\mathrm L}})$. Combining the two estimates completes the proof.
	\end{proof}

\section{Fast iterative solver}\label{sec5}
The discretization developed in Section~\ref{sec3} leads to a dense $N\times N$ linear system with $N=2N_\theta N_sN_t$ unknowns, where $N_s$ is the number of scattering surfaces, and each surface has $2N_\theta$ azimuthal nodes and $N_t$ meridional nodes. Solving this system with a direct method is computationally infeasible for large-scale problems, as its complexity scales as $O(N^3)$. Consequently, we employ the GMRES iterative solver accelerated by the fast multipole method (FMM). Singular self-interactions are evaluated using the singular quadrature. For each target collocation point and each distinct source scatterer, the proximity indicator $\mu^\ast$ is used to determine whether the target lies close to the source surface. If $\mu^\ast\leq\mu_{\mathrm{near}}$, the interaction between that target point and the entire source surface is evaluated using the near-singular quadrature. The self-interaction and near-singular contributions are incorporated as direct local corrections. All remaining inter-scatterer interactions are evaluated using the standard tensor-product quadrature and accelerated by the FMM.

The core operation in each iteration is the matrix--vector product
\begin{equation}
	\boldsymbol{\varPsi}=\left(\frac{1}{2}\mathbb{I}+\mathbb{D}-\mathrm{i}\eta\mathbb{S}\right)\boldsymbol{\Phi}, \label{eq:gmres-matrix-vector-product}
\end{equation}
where $\boldsymbol{\Phi}$ denotes the input vector for the current matrix--vector product and $\boldsymbol{\varPsi}$ denotes the corresponding output. For each boundary $\Gamma_i$, the local density vector is given by
\begin{equation}
    \boldsymbol{\Phi}^{i}
    =\bigl(\phi_{0,1}^{i},\ldots,\phi_{0,N_t}^{i},
    \ldots,\phi_{2N_\theta-1,1}^{i},\ldots,\phi_{2N_\theta-1,N_t}^{i}\bigr)^{\top}
    \qquad i=1,\ldots,N_s,
\end{equation}
Therefore, the $i$th output block is given by
\begin{equation}
	\boldsymbol{\varPsi}^{i}=\frac{1}{2}\boldsymbol{\Phi}^{i}+\sum_{j=1}^{N_s}\mathbb{D}_{ij}\boldsymbol{\Phi}^{j}-\mathrm{i}\eta\sum_{j=1}^{N_s}\mathbb{S}_{ij}\boldsymbol{\Phi}^{j}. \label{eq:gmres-block-matrix-vector-product}
\end{equation}

We focus on evaluating the double-layer contribution, since the single-layer contribution can be treated analogously. At the target node $\boldsymbol{x}_{mp}^{i}$, this contribution takes the form
\begin{equation}
	\psi_{mp}^{i}=\sum_{j=1}^{N_s}\sum_{l=0}^{2N_\theta-1}\sum_{q=1}^{N_t}D_{mp,lq}^{ij}\phi_{lq}^{j}. \label{eq:double-layer-matrix-vector-product}
\end{equation}
The matrix entries are evaluated using the singular, near-singular, and nonsingular quadrature rules developed in Section~\ref{sec4}, according to the corresponding target--source interaction.

Let $\mu_{mp}^{ij,\ast}$ denote the corresponding proximity indicator defined in~\eqref{eq:proximity-indicator}, with the closest-point parameter determined by~\eqref{eq:closest-point-parameter}. For each target node, define the set of source surfaces requiring near-singular quadrature by
\begin{equation}
	\mathcal{N} _{mp}^{i}:=\left\{j\in\{1,\ldots,N_s\}\setminus\{i\}:\mu_{mp}^{ij,\ast}\leq\mu_{\mathrm{near}}\right\}. \label{eq:near-singular-source-set}
\end{equation}
The self-interaction with $\Gamma_i$ is evaluated using the singular quadrature. For $j\neq i$, the interaction with $\Gamma_j$ is evaluated using the near-singular quadrature if $j\in\mathcal{N} _{mp}^{i}$ and using the standard tensor-product quadrature otherwise.

According to the classification in~\eqref{eq:near-singular-source-set}, \eqref{eq:double-layer-matrix-vector-product} is decomposed as
\begin{equation}
	\begin{aligned}
		\psi_{mp}^{i}={}&\sum_{l=0}^{2N_\theta-1}\sum_{q=1}^{N_t}D_{mp,lq}^{ii}\phi_{lq}^{i}+\sum_{j\in\mathcal{N} _{mp}^{i}}\sum_{l=0}^{2N_\theta-1}\sum_{q=1}^{N_t}D_{mp,lq}^{ij}\phi_{lq}^{j}+\sum_{\substack{j\neq i\\j\notin\mathcal{N} _{mp}^{i}}}\sum_{l=0}^{2N_\theta-1}\sum_{q=1}^{N_t}D_{mp,lq}^{ij}\phi_{lq}^{j}.
	\end{aligned}
	\label{eq:double-layer-interaction-decomposition}
\end{equation}
The first and second terms in~\eqref{eq:double-layer-interaction-decomposition} are evaluated directly using the singular and near-singular quadrature rules developed in Subsections~\ref{subsec:singular-and-nearly}, respectively. The third term is evaluated using the standard tensor-product quadrature described in Subsection~\ref{subsec:nonsingular}.
More specifically, the third term in~\eqref{eq:double-layer-interaction-decomposition} is approximated by
\begin{equation}
	\begin{aligned}
		&\sum_{\substack{j\neq i\\j\notin\mathcal{N} _{mp}^{i}}}\sum_{l=0}^{2N_\theta-1}\sum_{q=1}^{N_t}D_{mp,lq}^{ij}\phi_{lq}^{j}\approx\frac{\pi}{N_\theta}\sum_{\substack{j\neq i\\j\notin\mathcal{N} _{mp}^{i}}}\sum_{l=0}^{2N_\theta-1}\sum_{q=1}^{N_t}D_{ij}(\theta_m,t_p;\theta_l,t_q)J_j(t_q)\omega_q\phi_{lq}^{j}.
	\end{aligned}
	\label{eq:double-layer-standard-contribution}
\end{equation}

To combine the three types of interactions, we subtract the standard tensor-product approximations of the self and near-singular contributions to define a local high-order correction
\begin{equation}
	\begin{aligned}
		C_{mp}^{i}:={}&\sum_{l=0}^{2N_\theta-1}\sum_{q=1}^{N_t}D_{mp,lq}^{ii}\phi_{lq}^{i}+\sum_{j\in\mathcal{N} _{mp}^{i}}\sum_{l=0}^{2N_\theta-1}\sum_{q=1}^{N_t}D_{mp,lq}^{ij}\phi_{lq}^{j}\\
		&-\frac{\pi}{N_\theta}\sum_{l=0}^{2N_\theta-1}\sum_{\substack{q=1\\(l,q)\neq(m,p)}}^{N_t}D_{ii}(\theta_m,t_p;\theta_l,t_q)J_i(t_q)\omega_q\phi_{lq}^{i}\\
		&-\frac{\pi}{N_\theta}\sum_{j\in\mathcal{N}^i_{mp}}\sum_{l=0}^{2N_\theta-1}\sum_{q=1}^{N_t}D_{ij}(\theta_m,t_p;\theta_l,t_q)J_j(t_q)\omega_q\phi_{lq}^{j}.
	\end{aligned}
	\label{eq:double-layer-local-correction}
\end{equation}
The double-layer contribution can therefore be written as
\begin{equation}
	\psi_{mp}^{i}\approx C_{mp}^{i}+\frac{\pi}{N_\theta}\sum_{j=1}^{N_s}\sum_{l=0}^{2N_\theta-1}\sum_{\substack{q=1\\(j,l,q)\neq(i,m,p)}}^{N_t}\frac{\partial G_\kappa(\boldsymbol{x}_{mp}^{i},\boldsymbol{x}_{lq}^{j})}{\partial\boldsymbol{n}_{\boldsymbol{y}}}J_j(t_q)\omega_q\phi_{lq}^{j}. \label{eq:double-layer-corrected-fmm}
\end{equation}
The local correction in~\eqref{eq:double-layer-local-correction} is evaluated directly, whereas the global standard-quadrature contribution in~\eqref{eq:double-layer-corrected-fmm} is computed by the FMM. The azimuthal integrals required for the local correction are computed using the modal formulation developed in Subsubsection~\ref{subsubsec:kernel-decomposition-azimuthal-integration} for both singular and nearly singular interactions, with the Fourier coefficients of the smooth angular factors obtained efficiently by the FFT. Since direct corrections are restricted to self-interactions and the nearby source surfaces in $\mathcal{N} _{mp}^{i}$, they constitute only a small fraction of all target--source interactions, and the resulting computational overhead remains modest. For fixed geometry, wavenumber, and discretization and quadrature parameters, the coefficients of the local correction $C_{mp}^i$ can be precomputed and reused throughout the GMRES iterations, avoiding repeated quadrature evaluations. 

\section{Numerical examples}
\label{sec6}

This section presents numerical examples to show the accuracy, convergence, and efficiency of the proposed method. The resulting linear systems are solved using GMRES~\cite{saad1986gmres}. All computations are performed on a workstation equipped with 64 GB of RAM and an Intel Xeon Silver 4210R CPU.

\subsection{Accuracy and stability test}

For accuracy tests, we prescribe boundary data using an analytic exterior solution generated by point sources inside the scatterers. Let $\boldsymbol{z}_i\in\Omega_i$, $i=1,\ldots, N_s$, denote one source location inside each scatterer. The reference solution is defined by
\begin{equation}
    u^{\mathrm{ref}}(\boldsymbol{x})=\sum_{i=1}^{N_s}G_{\kappa}(\boldsymbol{x},\boldsymbol{z}_i), \qquad \boldsymbol{x}\in\Omega_e. \label{eq:reference_solution}
\end{equation}
The Dirichlet data in~\eqref{eq:multi-BVP} are prescribed as the boundary trace of this reference solution.

Let $u_h$ be the numerical approximation to the exterior field. The maximum and discrete $L^2$ errors are evaluated at observation points $\{\boldsymbol{y}_k\}_{k=1}^{N_{\mathrm{obs}}}$ on a sphere enclosing all scatterers, i.e.,
\begin{equation*}
    E_{\infty}=\max_{1\leq k\leq N_{\mathrm{obs}}}\left|u_h(\boldsymbol{y}_k)-u^{\mathrm{ref}}(\boldsymbol{y}_k)\right|, \qquad E_2=\sqrt{\frac{1}{N_{\mathrm{obs}}}\sum_{k=1}^{N_{\mathrm{obs}}}\left|u_h(\boldsymbol{y}_k)-u^{\mathrm{ref}}(\boldsymbol{y}_k)\right|^2}. 
\end{equation*}

\begin{figure}[htbp]
	\centering
	\begin{subfigure}[b]{0.43\textwidth}
		\centering
		\includegraphics[width=\textwidth,trim={1cm 1cm 1cm 1cm},clip]{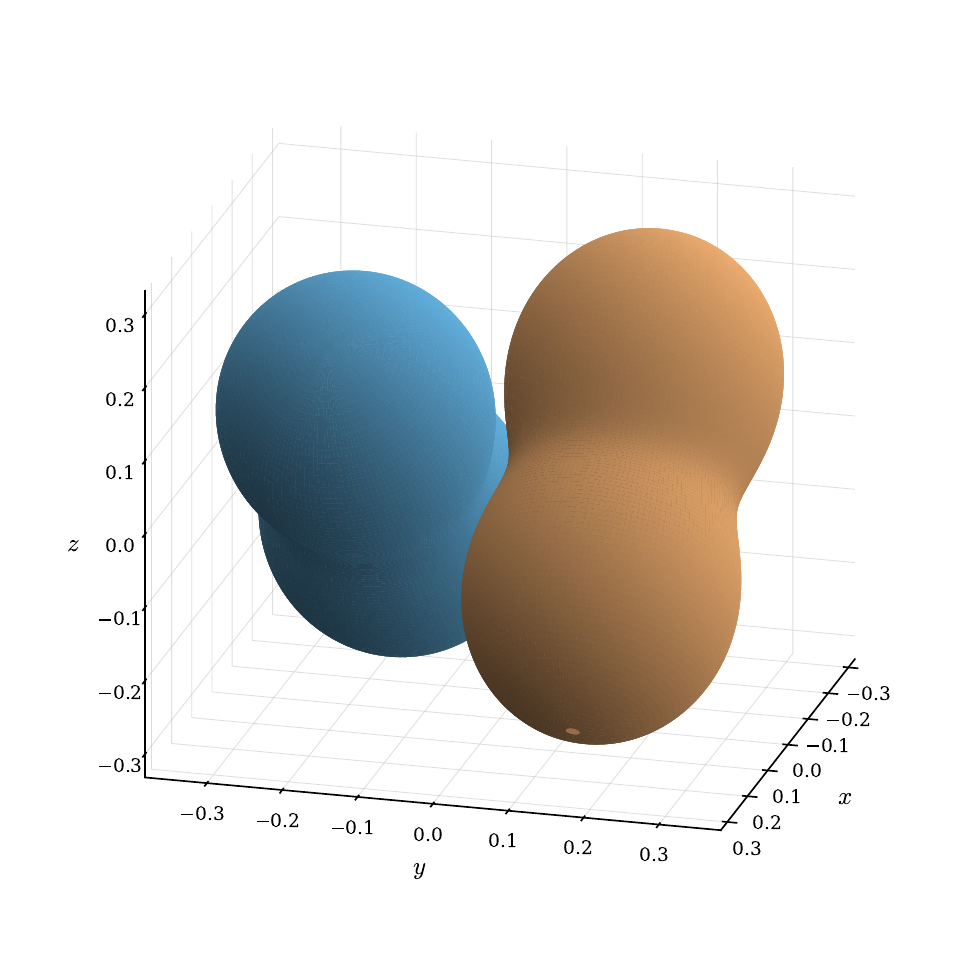}
		\caption{Geometry.}
		\label{fig:peanut-geometry}
	\end{subfigure}
	\hfill
	\begin{subfigure}[b]{0.55\textwidth}
		\centering
		\includegraphics[width=\textwidth,trim={350bp 180bp 360bp 150bp},clip]{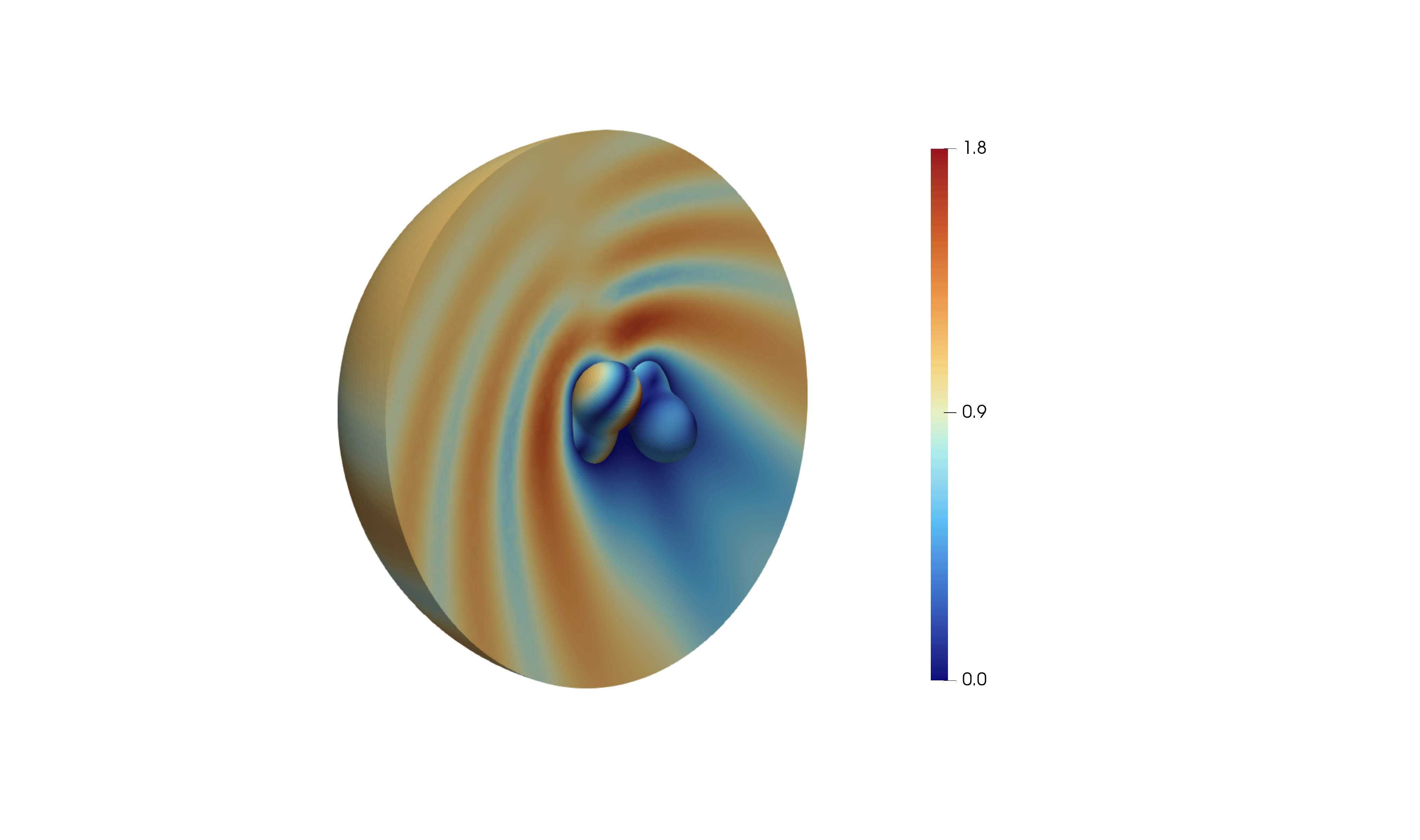}
		\caption{Magnitudes of the surface density and total field.}
		\label{fig:peanut-field}
	\end{subfigure}
	\caption{Geometry of the two peanut-shaped scatterers with $d_{\min}=0.08$ and numerical results for $\kappa=10$.}
	\label{fig:peanut-geometry-and-field}
\end{figure}

We first consider two identical peanut-shaped axisymmetric scatterers with nonparallel axes of revolution. The minimum surface-to-surface distance between them is set to $d_{\min}=0.002$. Their meridian curves are parameterized by
\begin{equation}
	\boldsymbol{\rho}_i(t)=\left(r(t)\sin\!\left(\frac{\pi}{2}(t+1)\right),\,-r(t)\cos\!\left(\frac{\pi}{2}(t+1)\right)\right), \qquad t\in[-1,1], \quad i=1,2, \label{eq:meridian-parametrization}
\end{equation}
with radius function
\begin{equation*}
	r(t)=0.25\left(1+0.4\cos\bigl(\pi(t+1)\bigr)\right).
\end{equation*}
The axes of revolution pass through $\boldsymbol{c}_1\approx(0,-0.1532,0)$, $\boldsymbol{c}_2\approx(0,0.1532,0)$ with direction vectors $\mathbf e_{1}=(1,0,1)/\sqrt{2}$ and $\mathbf e_{2}=(-1,0,1)/\sqrt{2}$. The surface parametrizations of the two scatterers then follow from~\eqref{eq:surface-parametrization}. The geometry of the two scatterers is illustrated in Fig.~\ref{fig:peanut-geometry}.

We set the wavenumber to $\kappa=2.0$, the coupling parameter to $\eta=1.0$, and the Fourier truncation order in~\eqref{eq:smooth-factor-fourier-expansion} to $K=10$. For singular self-interactions, the Gauss--GLOFs quadrature uses $N_{\mathrm L}=90$ and $\beta=9$. For near-singular interactions, we set the threshold in~\eqref{eq:near-singular-criterion} to $\mu_{\mathrm{near}}=0.2$ and use $N_{\mathrm L}=60$ and $\beta=7.5$. These quadrature parameters are selected empirically through numerical tests, taking into account the wavenumber, the curvature of the generating curves, and the desired accuracy. The point sources used to generate the reference solution in~\eqref{eq:reference_solution} are located at the centers of the respective scatterers, namely $\boldsymbol{z}_1\approx(0,-0.1532,0)$ and $\boldsymbol{z}_2\approx(0,0.1532,0)$.

To examine convergence in each coordinate direction, we first fix the number of meridional nodes at $N_t=64$ and increase the number of azimuthal nodes $2N_\theta$ through $2,4,8,16,32,$ and $64$. We then fix $2N_\theta=64$ and increase $N_t$ through the same values. The results are presented in Tables~\ref{tab:azimuthal-convergence} and~\ref{tab:meridional-convergence}. We compare the errors with and without near-singular correction, where $2N_\theta N_t$ denotes the number of degrees of freedom per scatterer, giving a total of $4N_\theta N_t$ for the two-scatterer configuration. The quadrature scheme depends on whether \(\mu_{\rm near}\) is zero. If \(\mu_{\rm near}= 0\), inter-scatterer interactions are evaluated using the standard tensor-product quadrature; otherwise (\(\mu_{\rm near}\neq 0\)), interactions satisfying~\eqref{eq:near-singular-criterion} are evaluated using the near-singular Gauss--GLOFs quadrature.
Singular self-interactions are treated in the same way in both cases. With near-singular correction, the errors decrease rapidly and reach the order of $10^{-12}$ at $N_t=64$ and $2N_\theta=32$. Without the correction, the errors decrease much more slowly. The relatively small decrease in the errors when $2N_\theta$ increases from $32$ to $64$, together with the much larger decrease when $N_t$ increases from $32$ to $64$, suggests that the accuracy of the corrected results is more sensitive to the meridional resolution over the tested range.
\begin{table}[H]
	\centering
	\caption{Azimuthal convergence as $2N_\theta$ increases from $2$ to $64$ with $N_t=64$.}
	\label{tab:azimuthal-convergence}
	\begin{tabular}{ccccccc}
		\toprule
		\multirow{2}{*}{$2N_\theta N_t$} & \multirow{2}{*}{$2N_\theta$} & \multirow{2}{*}{$N_t$} & \multicolumn{2}{c}{$E_{\infty}$} & \multicolumn{2}{c}{$E_2$} \\
		\cmidrule(lr){4-5}\cmidrule(lr){6-7}
		& & & $\mu_{\mathrm{near}}=0$ & $\mu_{\mathrm{near}}=0.2$ & $\mu_{\mathrm{near}}=0$ & $\mu_{\mathrm{near}}=0.2$ \\
		\midrule
		128 & 2 & 64 & 2.79875e-02 & 2.31225e-02 & 1.44380e-02 & 9.48749e-03 \\
		256 & 4 & 64 & 1.29721e-03 & 2.19821e-03 & 9.98372e-04 & 1.72745e-03 \\
		512 & 8 & 64 & 2.42175e-04 & 1.21730e-05 & 1.96154e-04 & 9.19072e-06 \\
		1024 & 16 & 64 & 3.58975e-06 & 3.34225e-08 & 2.83639e-06 & 2.57299e-08 \\
		2048 & 32 & 64 & 2.48957e-06 & 2.31961e-12 & 1.94201e-06 & 1.78449e-12 \\
		4096 & 64 & 64 & 2.58673e-07 & 8.86554e-13 & 2.01853e-07 & 6.77347e-13 \\
		\bottomrule
	\end{tabular}
\end{table}
\begin{table}[H]
	\centering
	\caption{Meridional convergence as $N_t$ increases from $2$ to $64$ with $2N_\theta=64$.}
	\label{tab:meridional-convergence}
	\begin{tabular}{ccccccc}
		\toprule
		\multirow{2}{*}{$2N_\theta N_t$} & \multirow{2}{*}{$2N_\theta$} & \multirow{2}{*}{$N_t$} & \multicolumn{2}{c}{$E_{\infty}$} & \multicolumn{2}{c}{$E_2$} \\
		\cmidrule(lr){4-5}\cmidrule(lr){6-7}
		& & & $\mu_{\mathrm{near}}=0$ & $\mu_{\mathrm{near}}=0.2$ & $\mu_{\mathrm{near}}=0$ & $\mu_{\mathrm{near}}=0.2$ \\
		\midrule
		128 & 64 & 2 & 1.24334e-02 & 1.57923e-02 & 9.89702e-03 & 1.11567e-02 \\
		256 & 64 & 4 & 7.62056e-03 & 5.89555e-03 & 4.85180e-03 & 3.56195e-03 \\
		512 & 64 & 8 & 2.34838e-04 & 1.54382e-04 & 1.95924e-04 & 1.19204e-04 \\
		1024 & 64 & 16 & 1.39063e-05 & 2.10680e-06 & 1.11792e-05 & 1.72852e-06 \\
		2048 & 64 & 32 & 4.16845e-08 & 8.45117e-10 & 3.26790e-08 & 7.12569e-10 \\
		4096 & 64 & 64 & 2.58673e-07 & 8.86533e-13 & 2.01853e-07 & 6.77347e-13 \\
		\bottomrule
	\end{tabular}
\end{table}

Intuitively, we know that the near-singular quadrature becomes more and more important as the scatterers approach each other. In the following test, we decrease $d_{\min}$ from $2$ to $2\times10^{-7}$ while fixing $N_t=64$ and $2N_\theta=32$ and retain the other numerical parameters from the preceding experiment. We compare the numerical results calculated by setting $\mu_{\mathrm{near}}=0, 0.2$ in Table~\ref{tab:gap-stability}. It shows that both settings yield absolute errors below $10^{-12}$ at the relatively large separation $d_{\min}=2$. As the minimum distance decreases to $d_{\min}=2\times10^{-7}$, errors without near-singular correction stop at the order of $10^{-6}$, while the corrected quadrature still leads to an accuracy of the order $10^{-12}$. These results demonstrate the importance of high-order quadrature for nearly singular integrals in maintaining high accuracy for closely spaced scatterers.
\begin{table}[H]
	\centering
	\caption{Comparison of the errors $E_{\infty}$ and $E_2$ with respect to the minimum separation distance $d_{\min}$ for $N_t=64$ and $2N_\theta=32$.}
	\label{tab:gap-stability}
	\begin{tabular}{ccccc}
		\toprule
		\multirow{2}{*}{$d_{\min}$} & \multicolumn{2}{c}{$E_{\infty}$} & \multicolumn{2}{c}{$E_2$} \\
		\cmidrule(lr){2-3}\cmidrule(lr){4-5}
		& $\mu_{\mathrm{near}}=0$ & $\mu_{\mathrm{near}}=0.2$ & $\mu_{\mathrm{near}}=0$ & $\mu_{\mathrm{near}}=0.2$ \\
		\midrule
		2e+00 & 5.61922e-13 & 5.61922e-13 & 3.56694e-13 & 3.56694e-13 \\
		2e-01 & 7.38685e-13 & 7.38685e-13 & 5.80086e-13 & 5.80086e-13 \\
		2e-02 & 1.39788e-07 & 1.26149e-12 & 1.09217e-07 & 9.48688e-13 \\
		2e-03 & 2.48957e-06 & 2.31961e-12 & 1.94201e-06 & 1.78449e-12 \\
		2e-04 & 3.81450e-06 & 2.28680e-12 & 2.97298e-06 & 1.75858e-12 \\
		2e-05 & 3.61226e-06 & 2.29418e-12 & 2.81502e-06 & 1.76434e-12 \\
		2e-06 & 3.59066e-06 & 2.28612e-12 & 2.79817e-06 & 1.75806e-12 \\
		2e-07 & 3.58846e-06 & 2.28584e-12 & 2.79645e-06 & 1.75778e-12 \\
		\bottomrule
	\end{tabular}
\end{table}

A higher threshold for near-interaction $\mu_{\mathrm{near}}$ leads to more corrections and hence increases the computational cost. Fortunately, we do not need a high threshold to achieve machine accuracy. For example, we fix $d_{\min}=2\times10^{-3}$, $N_t=64$, and $2N_\theta=32$, and test $\mu_{\mathrm{near}}$ from $0$ to $0.25$. The absolute errors are reported in Table~\ref{tab:near-threshold}.
As $\mu_{\mathrm{near}}$ increases from $0.05$ to $0.2$, the infinity error decreases from $10^{-9}$ to $10^{-12}$. 
\begin{table}[H]
	\centering
	\caption{Absolute errors for different near-interaction thresholds at $d_{\min}=2\times10^{-3}$ with $N_t=64$ and $2N_\theta=32$.}
	\label{tab:near-threshold}
	\begin{tabular}{ccccc}
		\toprule
		$\mu_{\mathrm{near}}$ & $N_t$ & $2N_\theta$ & $E_{\infty}$ & $E_2$ \\
		\midrule
		0 & 64 & 32 & 2.48957e-06 & 1.94201e-06 \\
		0.05 & 64 & 32 & 6.82287e-09 & 5.26829e-09 \\
		0.10 & 64 & 32 & 2.98608e-10 & 2.33594e-10 \\
		0.15 & 64 & 32 & 8.81535e-12 & 6.99920e-12 \\
		0.20 & 64 & 32 & 2.31961e-12 & 1.78449e-12 \\
		0.25 & 64 & 32 & 8.39019e-13 & 6.50475e-13 \\
		\bottomrule
	\end{tabular}
\end{table}

We also test a plane-wave scattering by the same two peanut-shaped scatterers, with $d_{\min}=0.08$ and centers $\boldsymbol{c}_{1,2}\approx(0,\mp0.1958,0)$. We set $\kappa=10.0$ and prescribe the incident field
\begin{equation}
	u^{\mathrm{inc}}(\boldsymbol{x})
	=\mathrm{e}^{\mathrm{i}\kappa\boldsymbol{x}\cdot\boldsymbol{d}},
	\qquad \boldsymbol{d}=(0,1,-1)/\sqrt{2}.
	\label{eq:plane_incident_wave}
\end{equation}
The sound-soft boundary condition gives $g(\boldsymbol{x})=-u^{\mathrm{inc}}(\boldsymbol{x})$.
Figure~\ref{fig:peanut-field} depicts the magnitudes of the boundary-density $\phi$ and the total-field $u^{\mathrm{tot}}=u+u^{\mathrm{inc}}$.

\subsection{Efficiency test}
	In this example, we consider a large-scale problem with a $10\times10\times10$ array of 1,000 identical axisymmetric scatterers. Their meridian curves are parameterized as in~\eqref{eq:meridian-parametrization}, with the radius function
	\begin{equation}
		r(t)=\frac{7}{32}\cos^4\!\left(\frac{\pi}{2}(t+1)\right)-\frac{3}{16}\cos^2\!\left(\frac{\pi}{2}(t+1)\right)+\frac{43}{160}. \label{eq:radius-function}
	\end{equation}
	The axes of revolution pass through the respective centers and are parallel within each horizontal layer, with their directions alternating between $(1,0,1)/\sqrt{2}$ and $(-1,0,1)/\sqrt{2}$ in successive layers along the $z$-axis. The surface parameterizations of the scatterers then follow from~\eqref{eq:surface-parametrization}. The minimum surface-to-surface distance between neighboring scatterers is set to $0.1$. It is worth pointing out that the proposed algorithm can be applied to much more general configurations in which each scatterer can have different meridian curves and revolution axes. For implementation simplicity, all scatterers in the same layer are assigned the same shape and revolution axes in this example.

\begin{figure}[htbp]
		\centering
		\begin{subfigure}[t]{0.52\textwidth}
			\centering
			\includegraphics[width=\linewidth,trim={324bp 79bp 526bp 85bp},clip]{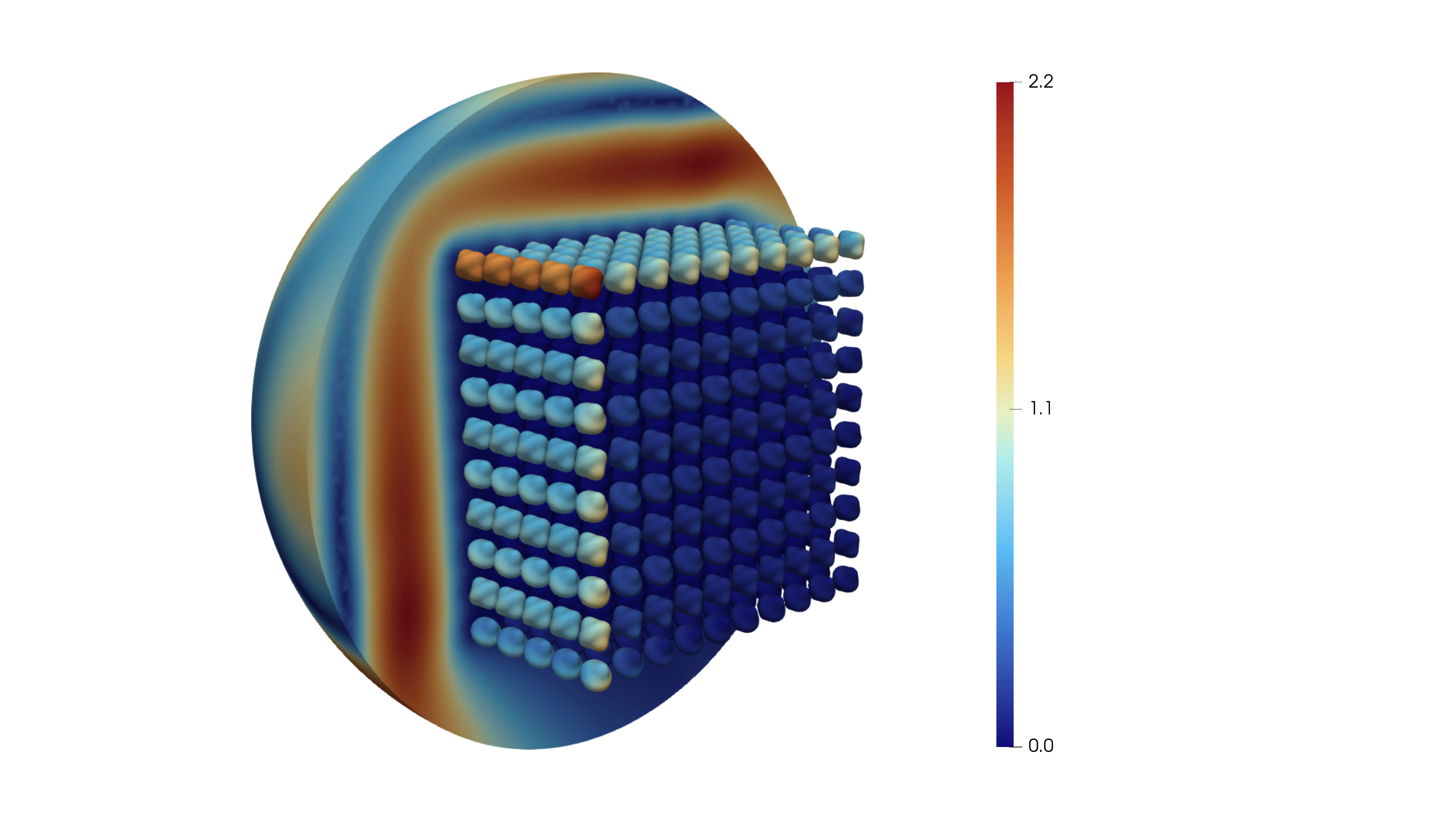}
			\caption{Magnitudes of the surface density and total-field.}
			\label{fig:surface-field}
		\end{subfigure}
		\hfill
		\begin{subfigure}[t]{0.46\textwidth}
			\centering
			\includegraphics[width=0.985\linewidth,trim={17bp 1bp 1bp 27bp},clip]{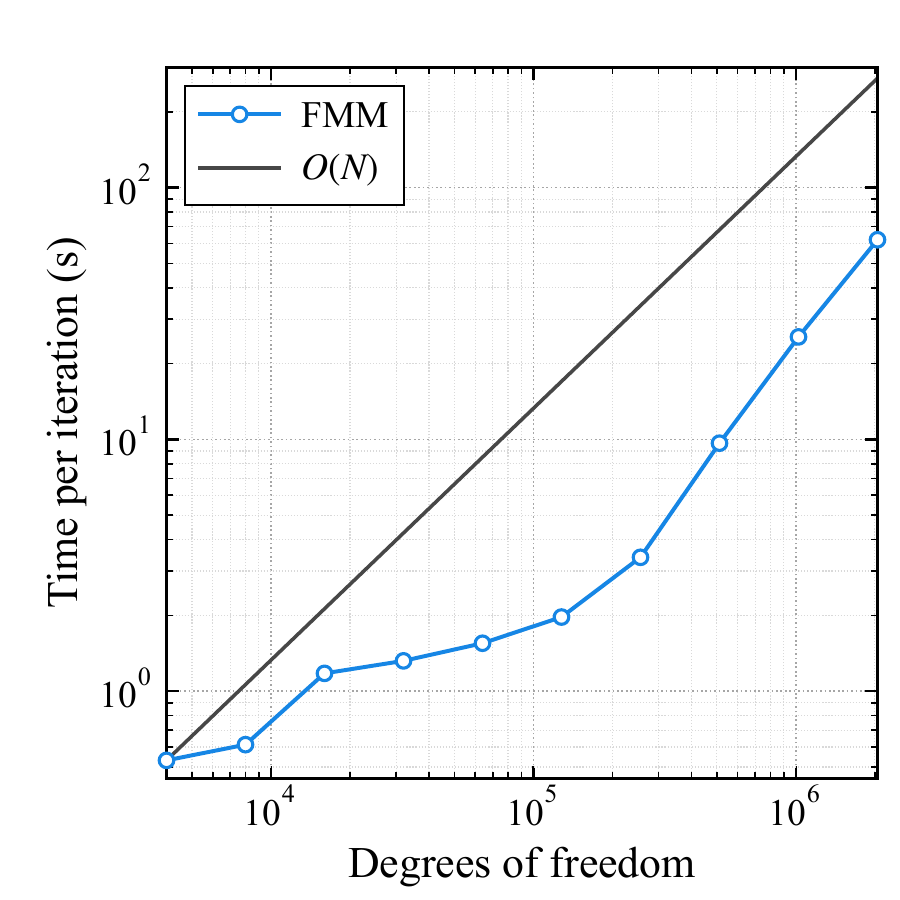}
			\caption{CPU time per iteration v.s. dof}
			\label{fig:cpu-time}
		\end{subfigure}
		\caption{Numerical solution and computational performance.}
		\label{fig:field-and-performance}
	\end{figure}

	The wavenumber is set to $\kappa=2.0$ and the incident plane wave~\eqref{eq:plane_incident_wave} with propagation direction $\boldsymbol{d}=(0,1,-1)/\sqrt{2}$ is used. With the array fixed, we alternately increase the number of azimuthal nodes $2N_\theta$ and meridional nodes $N_t$ to test the efficiency of the algorithm. Figure~\ref{fig:field-and-performance}(a) presents the magnitudes of the boundary density and of the total field. The reduced total-field magnitude within the array is consistent with shadowing effects in the ordered lattice. Figure~\ref{fig:field-and-performance}(b) shows the CPU time per iteration vs. the total number of degrees of freedom $N$, together with a linear reference line. This example, with up to $2.048e+6$ degrees of freedom, demonstrates the computational efficiency of the proposed method for large-scale multiple-scattering problems involving axisymmetric scatterers with nonparallel axes of revolution.

\section{Conclusion}\label{sec7}
We developed an efficient high-order boundary integral method for three-dimensional acoustic scattering by multiple axisymmetric scatterers with arbitrarily oriented axes of revolution. The method combines kernel decomposition, azimuthal modal integration, and composite Gauss--GLOFs quadrature to compute singular self-interactions and nearly singular inter-body interactions within the same framework. In particular, closest-point-based interval splitting concentrates meridional quadrature nodes near singular regions, enabling highly accurate evaluation of interactions between close scatterers. The quadrature for singular and nearly singular boundary integrals are incorporated as local corrections to the standard tensor-product discretization, combining high-order local integration with FMM-accelerated global summation. We also derive error estimates for the singular contributions to the self-interaction matrix entries by analyzing the azimuthal Fourier interpolation and meridional Gauss--GLOFs quadrature errors. Numerical results demonstrate high-order convergence, maintained accuracy at very small separation distances, and efficient matrix-vector products for large-scale configurations. Future work will focus on extending the method to more general geometries and developing effective preconditioners for strongly coupled multiple-scattering problems.

\vskip 10pt
\noindent{\large\bf Acknowledgment}
\vskip 6pt
The research  is  supported by NSFC (Grant No. 12371394) and  the Foundation Sciences of Hunan Province (Grant No. 2024JC0006). 

\appendix
\section{Evaluation of Legendre functions of half-integer degree}
\label{app:legendre-evaluation}

The azimuthal modal formulas require the Legendre functions of the second kind $Q_{\lambda-\frac12}(\sigma)$, with $\sigma>1$ and $\lambda\in\mathbb{Z}$. It follows from~\cite{olver2010nist} that
\begin{equation*}
	Q_{-\lambda-\frac12}(\sigma)=Q_{\lambda-\frac12}(\sigma), \qquad \lambda\in\mathbb{Z}.
\end{equation*}
As an example, we have $Q_{-\frac32}(\sigma)=Q_{\frac12}(\sigma)$. Thus, only nonnegative mode indices need to be considered.

The two initial values $Q_{-\frac12}(\sigma)$ and $Q_{\frac12}(\sigma)$ can be expressed in terms of the complete elliptic integrals of the first and second kinds, which are defined as follows
\begin{equation*}
	K(\mu)\coloneqq\int_0^{\pi/2}\frac{\mathrm{d}\theta}{\sqrt{1-\mu\sin^2\theta}},
	\quad
	E(\mu)\coloneqq\int_0^{\pi/2}\sqrt{1-\mu\sin^2\theta}\,\mathrm{d}\theta,
	\quad 0<\mu<1.
\end{equation*}
These initial values are given by
\begin{align*}
	Q_{-\frac12}(\sigma)
	=
	\sqrt{\frac{2}{\sigma+1}}\,
	K\!\left(\frac{2}{\sigma+1}\right),\quad
	Q_{\frac12}(\sigma)
	=
	\sigma\sqrt{\frac{2}{\sigma+1}}\,
	K\!\left(\frac{2}{\sigma+1}\right)
	-
	\sqrt{2(\sigma+1)}\,
	E\!\left(\frac{2}{\sigma+1}\right).
\end{align*}
For higher modes, the functions satisfy the three-term recurrence
\begin{equation*}
	Q_{\lambda-\frac12}(\sigma)
	=
	\frac{4(\lambda-1)}{2\lambda-1}\,
	\sigma Q_{\lambda-\frac32}(\sigma)
	-
	\frac{2\lambda-3}{2\lambda-1}\,
	Q_{\lambda-\frac52}(\sigma).
\end{equation*}
The derivatives required for the double-layer modal kernels can be evaluated using
\begin{equation*}
	Q_{\lambda-\frac12}'(\sigma)
	=
	\frac{2\lambda-1}{2(\sigma^2-1)}
	\left[
		\sigma Q_{\lambda-\frac12}(\sigma)
		-
		Q_{\lambda-\frac32}(\sigma)
	\right].
\end{equation*}
For Gauss--GLOFs nodes close to the target parameter, we retain the parameter offsets and compute the meridional separation by Taylor expansion. To avoid cancellation near $\sigma=1$, we directly compute $\sigma-1=|\boldsymbol{\rho}_T-\boldsymbol{\rho}_j(t')|^2/(2r_T r_j(t'))$.

For fixed $\sigma>1$, forward recurrence becomes numerically unstable as the mode index increases, because roundoff errors can excite the growing solution of the recurrence. Although it may yield adequate accuracy when $\sigma$ is close to unity and the required mode indices are moderate, its accuracy depends on both $\sigma$ and the largest mode index. A stable alternative is Miller's algorithm~\cite{gautschi1967computational}, which uses backward recurrence from a sufficiently large mode index, followed by normalization using $Q_{-\frac12}(\sigma)$. The starting mode index is increased until the computed values converge to the prescribed tolerance.

\end{document}